\documentclass[onefignum,onetabnum]{siamart251216}
\usepackage[utf8]{inputenc}
\usepackage{amssymb,amsfonts}
\usepackage{graphicx}
\usepackage{tikz}
\usepackage{comment}
\usepackage{booktabs,array}

\newsiamremark{remark}{Remark}
\newcommand{\R}{\mathbb R}
\newcommand{\vf}{\varphi}
\newcommand{\eps}{\varepsilon}
\newcommand{\Y}{\mathcal Y_T}
\newcommand{\E}{\mathcal E_T}
\newcommand{\Pot}{\mathcal Z_T}
\newcommand{\W}{\mathcal W}
\newcommand{\Cc}{\mathcal C}
\newcommand{\ii}{\int_0^T\!\!\int_{\alpha(t)}^{\beta(t)}}

\newcommand{\iiot}{\int_0^T\!\!\int_{\omega(t)}}
\newcommand{\sh}{^{\sharp}}
\newcommand{\vfh}{\hat\vf}
\newcommand{\vfc}{\check\vf}
\newcommand{\abar}{\overline{\alpha_0}}
\newcommand{\bbar}{\overline{\beta_0}}

\headers{KdV in non-cylindrical domains}{R. de A. Capistrano-Filho and F. A. Gallego}

\title{Internal controllability of the Korteweg--de Vries equation in non-cylindrical domains\thanks{\funding{Capistrano-Filho was partially supported by CAPES/CO\-FE\-CUB grant number 88887.879175/2023-00, CNPq grant numbers 301744/2025-4 and 421573/2023-6, and PROPG (UFPE) \textit{via} PROAP resources. Gallego was partially supported by the Hermes UNAL project no. 66433, and {Minciencias} Project no. 110992/contract number 112721-052-2025.\\
Corresponding author: \url{roberto.capistranofilho@ufpe.br}}}}

\author{R. de A. Capistrano-Filho\thanks{Departamento de Matem\'atica, Universidade Federal de Pernambuco (UFPE), 50740-545, Recife (PE), Brazil
  (\email{roberto.capistranofilho@ufpe.br}).}
\and F. A. Gallego\thanks{Departamento de Matem\'aticas y Estad\'istica, Universidad Nacional de Colombia (UNAL), Cra 27 No. 64-60, 170003, Manizales, Colombia
  (\email{fagallegor@unal.edu.co}).}}

\begin{document}

\maketitle

\begin{abstract}
We prove a global Carleman estimate for the Airy operator on a time-dependent interval with a fixed or moving interior observation region. The estimate is derived in the physical variables and controls spatial traces at the moving endpoints for regular states. In the conjugated identity, the boundary motion contributes a single additional term proportional to the velocity of the left endpoint. This term is absorbed by increasing the Carleman parameter, so there is no smallness condition on the endpoint velocities. For an observation region with continuous endpoints, we construct the weight using a smooth subinterval contained in that region at every time. As an application, we obtain local controllability of the Korteweg--de Vries equation to uncontrolled trajectories in any positive time. The controllability conclusion also follows by localizing the cylindrical theory to a short time window. The estimate in the physical variables provides full-time weighted control and retains the endpoint traces, which are relevant to questions of moving-boundary observation and quantitative control.
\end{abstract}



\section{Introduction}

This paper is concerned with the internal controllability of the Korteweg--de Vries equation when the spatial domain moves with time. We show that, as in the case of a fixed interval, a control acting on an arbitrary subinterval $\omega(t)$ allows one to steer any initial state close to a trajectory of the system onto that trajectory, in any positive time and for arbitrary motions of the boundary { and of the control region}, provided that $\omega(t)$ remains inside the domain. Our main tool is a Carleman estimate in the non-cylindrical domain, valid on the whole time interval, and the controllability result is its first application.

\subsection{Background and motivation}
The Korteweg--de Vries (KdV) equation
\[
u_t+u_x+u_{xxx}+uu_x=0
\]
was derived by Boussinesq \cite{boussinesq} and by Korteweg and de Vries \cite{kdv1895} as a model for the unidirectional propagation of small amplitude long water waves in a channel. It is now one of the most studied nonlinear dispersive equations, since it describes the balance between weak nonlinearity and weak dispersion. When the equation is posed on a bounded interval $(0,L)$, three boundary conditions are needed, and the configuration
\[
{u(0,t)=u(L,t)=u_x(L,t)=0}
\]
has become the standard one in control theory since the work of Rosier \cite{Rosier}; the well-posedness of the corresponding initial-boundary value problems was studied, e.g., by Bona, Sun, and Zhang \cite{BSZ}.

The controllability of KdV was first studied by Russell and Zhang \cite{RZ96} on periodic domains with internal controls. On a bounded interval, Rosier \cite{Rosier} proved the exact controllability with a Neumann control at the right endpoint for noncritical lengths, Coron and Crépeau \cite{CC04} and Cerpa \cite{Cerpa07} treated critical lengths, and Rosier \cite{Rosier04} and Glass and Guerrero \cite{GG} obtained the null controllability with a left Dirichlet control; see the survey \cite{Cerpa14}. For internal controls, Capistrano-Filho, Pazoto, and Rosier \cite{capistrano2015internal} proved, by a Carleman estimate, the local controllability to trajectories with a control supported in an arbitrary subinterval $\omega$ of $(0,L)$. Carleman estimates for KdV with variable coefficients were obtained in \cite{BCCM14}, with applications to inverse problems, and, very recently, by Loyola \cite{loyola2025} for a \emph{piecewise constant} main coefficient with transmission conditions, with applications to controllability to trajectories and to the Lipschitz stability of an inverse problem; see also \cite{Crepeau16,CMZ20}.

In all these works the spatial domain does not depend on time. In many situations, however, the region occupied by the fluid changes with time (channels or tanks with moving walls, waves generated by a moving wavemaker \cite{Rosier04}, Stefan-type moving boundary problems for the modified KdV equation \cite{Rogers23}, numerical models on moving domains \cite{BBSV08}), and the velocity of the boundary is not small. This leads to equations posed in \emph{non-cylindrical domains}
\[
Q_T=\{(x,t):\ \alpha(t)<x<\beta(t),\ 0<t<T\}.
\]
Controllability in non-cylindrical domains has been studied for the wave equation \cite{BC81,CLG13,Sengouga18}, the Schr\"odinger equation \cite{MM94} and parabolic equations \cite{LMZ02,FLM16}; see \cite{KK14} for a survey. Observability with a \emph{moving} control region on a fixed domain was studied in \cite{MRR13,CSRZ14,LLTT17}. For KdV, well-posedness and decay in domains with moving boundaries were obtained in \cite{doronin2007kdv,BBSV08,benia2020existence}, but its controllability in non-cylindrical domains has not been addressed so far.

\subsection{Setting}
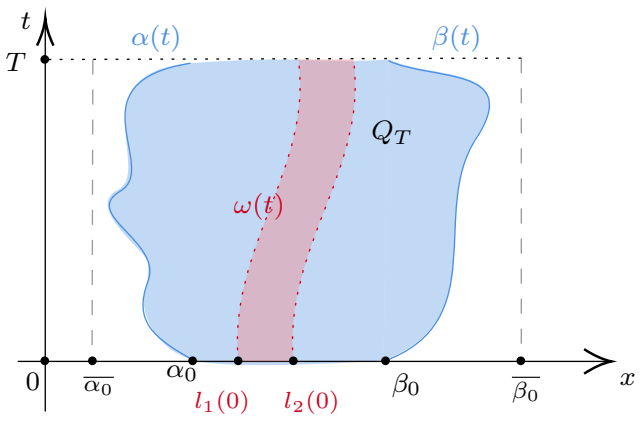
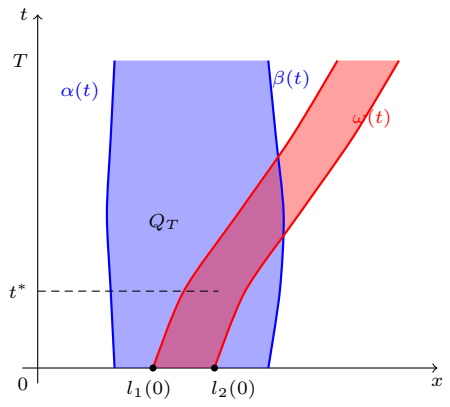
\begin{figure}[ht]
\centering
\begin{minipage}[c]{0.49\textwidth}\centering
\resizebox{!}{2.7cm}{%
\begin{tikzpicture}[x=0.75pt,y=0.75pt,yscale=-1,xscale=1]
\draw [color={rgb, 255:red, 74; green, 144; blue, 226 }  ,draw opacity=0 ][fill={rgb, 255:red, 74; green, 144; blue, 226 }  ,fill opacity=0.34 ]   (160,146) .. controls (178,145) and (101,151.04) .. (84,146.04) .. controls (67,141.04) and (63,125.04) .. (64.63,119.66) .. controls (66.25,114.29) and (66,111.04) .. (66,107.04) .. controls (66,103.04) and (40,85.04) .. (54,78) .. controls (68,70.96) and (38,31.04) .. (83,27.54) .. controls (128,24.04) and (134,28.04) .. (162,26) ;
\draw    (14,146.54) -- (249,146.54) ;
\draw [shift={(251,146.54)}, rotate = 180] [color={rgb, 255:red, 0; green, 0; blue, 0 }  ][line width=0.75]    (10.93,-4.9) .. controls (6.95,-2.3) and (3.31,-0.67) .. (0,0) .. controls (3.31,0.67) and (6.95,2.3) .. (10.93,4.9)   ;
\draw    (25,166.54) -- (25,11.54) ;
\draw [shift={(25,9.54)}, rotate = 90] [color={rgb, 255:red, 0; green, 0; blue, 0 }  ][line width=0.75]    (10.93,-3.29) .. controls (6.95,-1.4) and (3.31,-0.3) .. (0,0) .. controls (3.31,0.3) and (6.95,1.4) .. (10.93,3.29)   ;
\draw [color={rgb, 255:red, 74; green, 144; blue, 226 }  ,draw opacity=1 ]   (160,146.54) .. controls (204,130.54) and (178,86.54) .. (197,57.54) .. controls (216,28.54) and (179,34.54) .. (162,26.54) ;
\draw [color={rgb, 255:red, 74; green, 144; blue, 226 }  ,draw opacity=1 ]   (84,146.04) .. controls (68,137.04) and (60,130.54) .. (66,114.54) .. controls (72,98.54) and (39,88.04) .. (55,78.54) .. controls (71,69.04) and (35,35.04) .. (83,27.54) ;
\draw  [color={rgb, 255:red, 0; green, 0; blue, 0 }  ,draw opacity=0 ][fill={rgb, 255:red, 255; green, 124; blue, 124 }  ,fill opacity=0.37 ] (102,146.54) .. controls (98,100) and (132,70) .. (126,26) -- (148,26) .. controls (154,70) and (120,100) .. (124,146.54) -- cycle ;
\draw [color={rgb, 255:red, 208; green, 2; blue, 27 }  ,draw opacity=1 ] [dash pattern={on 0.84pt off 2.51pt}]  (102,146.54) .. controls (98,100) and (132,70) .. (126,26) ;
\draw [color={rgb, 255:red, 208; green, 2; blue, 27 }  ,draw opacity=1 ] [dash pattern={on 0.84pt off 2.51pt}]  (124,146.54) .. controls (120,100) and (154,70) .. (148,26) ;
\draw [color={rgb, 255:red, 155; green, 155; blue, 155 }  ,draw opacity=1 ] [dash pattern={on 4.5pt off 4.5pt}]  (44,26.04) -- (43.67,146.04) ;
\draw [color={rgb, 255:red, 155; green, 155; blue, 155 }  ,draw opacity=1 ] [dash pattern={on 4.5pt off 4.5pt}]  (215,25.5) -- (215,146.54) ;
\draw  [dash pattern={on 0.84pt off 2.51pt}]  (215,25.5) -- (25,26.04) ;
\draw [color={rgb, 255:red, 74; green, 144; blue, 226 }  ,draw opacity=0 ][fill={rgb, 255:red, 74; green, 144; blue, 226 }  ,fill opacity=0.34 ]   (160,146) .. controls (204,130) and (178,86) .. (197,57) .. controls (216,28) and (179,34) .. (162,26) ;
\foreach \xx in {24.8,43.8,83.8,102,124,160.8,214.8} {\fill (\xx,146.3) circle (1.3pt);}
\fill (24.8,26.0) circle (1.3pt);
\draw (108,157) node [anchor=north east][inner sep=0.75pt]  [font=\scriptsize,color={rgb, 255:red, 208; green, 2; blue, 27 }]  {$l_{1}(0)$};
\draw (119,157) node [anchor=north west][inner sep=0.75pt]  [font=\scriptsize,color={rgb, 255:red, 208; green, 2; blue, 27 }]  {$l_{2}(0)$};
\draw (99,78) node [anchor=north west][inner sep=0.75pt]  [font=\footnotesize,color={rgb, 255:red, 208; green, 2; blue, 27 }]  {$\omega(t)$};
\draw (16,149.94) node [anchor=north west][inner sep=0.75pt]  [font=\footnotesize]  {$0$};
\draw (8,21.94) node [anchor=north west][inner sep=0.75pt]  [font=\footnotesize]  {$T$};
\draw (253,149.94) node [anchor=north west][inner sep=0.75pt]  [font=\footnotesize]  {$x$};
\draw (162,149.94) node [anchor=north west][inner sep=0.75pt]  [font=\footnotesize]  {$\beta _{0}$};
\draw (72,146.94) node [anchor=north west][inner sep=0.75pt]  [font=\footnotesize]  {$\alpha _{0}$};
\draw (210,150.94) node [anchor=north west][inner sep=0.75pt]  [font=\scriptsize]  {$\overline{\beta _{0}}$};
\draw (39,150.94) node [anchor=north west][inner sep=0.75pt]  [font=\scriptsize]  {$\overline{\alpha _{0}}$};
\draw (14,5.94) node [anchor=north west][inner sep=0.75pt]  [font=\footnotesize]  {$t$};
\draw (154,49.4) node [anchor=north west][inner sep=0.75pt]  [font=\footnotesize]  {$Q_{T}$};
\draw (58,10.94) node [anchor=north west][inner sep=0.75pt]  [font=\footnotesize,color={rgb, 255:red, 74; green, 144; blue, 226 }  ,opacity=1 ]  {$\alpha ( t)$};
\draw (178,10.94) node [anchor=north west][inner sep=0.75pt]  [font=\footnotesize,color={rgb, 255:red, 74; green, 144; blue, 226 }  ,opacity=1 ]  {$\beta ( t)$};
\end{tikzpicture}
}\\[3pt]
{\footnotesize (a) $\omega(t)\subset D_t$ for all $t$ (hypothesis (H2)).}
\end{minipage}\hfill
\begin{minipage}[c]{0.49\textwidth}\centering
\resizebox{!}{2.7cm}{%
\begin{tikzpicture}[scale=1]
\draw[->] (-0.2,0) -- (5.2,0) node[below] {\scriptsize $x$};
\draw[->] (0,-0.2) -- (0,4.6) node[left] {\scriptsize $t$};
\node[below left] at (0,0) {\scriptsize $0$};
\node[left] at (0,4) {\scriptsize $T$};
\fill[blue,opacity=0.34]
  plot[smooth] coordinates {(1.0,0)(0.95,1)(0.9,2)(0.95,3)(1.0,4)}
  -- plot[smooth] coordinates {(3.0,4)(3.1,3)(3.2,2)(3.15,1)(3.0,0)}
  -- cycle;
\fill[red,opacity=0.37]
  plot[smooth] coordinates {(1.5,0)(1.9,1)(2.6,2)(3.3,3)(3.9,4)}
  -- plot[smooth] coordinates {(4.7,4)(4.1,3)(3.4,2)(2.7,1)(2.3,0)}
  -- cycle;
\draw[blue,thick] plot[smooth] coordinates {(1.0,0)(0.95,1)(0.9,2)(0.95,3)(1.0,4)};
\draw[blue,thick] plot[smooth] coordinates {(3.0,0)(3.15,1)(3.2,2)(3.1,3)(3.0,4)};
\draw[red,thick]  plot[smooth] coordinates {(1.5,0)(1.9,1)(2.6,2)(3.3,3)(3.9,4)};
\draw[red,thick]  plot[smooth] coordinates {(2.3,0)(2.7,1)(3.4,2)(4.1,3)(4.7,4)};
\draw[densely dashed] (0,1) -- (2.35,1);
\node[left] at (0,1) {\scriptsize $t^*$};
\fill (1.5,0) circle (1.3pt); \fill (2.3,0) circle (1.3pt);
\node[below,font=\scriptsize] at (1.45,-0.03) {$l_1(0)$};
\node[below,font=\scriptsize] at (2.55,-0.03) {$l_2(0)$};
\node[blue,font=\scriptsize] at (0.55,3.6) {$\alpha(t)$};
\node[blue,font=\scriptsize] at (3.3,3.75) {$\beta(t)$};
\node[red,font=\scriptsize]  at (4.35,3.25) {$\omega(t)$};
\node[font=\scriptsize] at (1.65,1.9) {$Q_T$};
\end{tikzpicture}
}\\[3pt]
{\footnotesize (b) $\omega(t)$ may leave $D_t$: it suffices that $\omega(t^*)\cap D_{t^*}\neq\emptyset$ for some $t^*$ (Corollary \ref{cor_meet}).}
\end{minipage}
\caption{{\footnotesize The domain $Q_T$ (blue) and the control region $\omega(t)=(l_1(t),l_2(t))$ (red).}}
\label{fig:fig1}\label{fig:meet}
\end{figure}

Let $T>0$ and $\alpha,\beta:[0,T]\to\R$ with $\alpha<\beta$. We set $D_t:=(\alpha(t),\beta(t))$, $\ell(t):=\beta(t)-\alpha(t)$, so that $Q_T=\{(x,t):\ t\in(0,T),\ x\in D_t\}$, and we denote by $\Sigma_\alpha$ and $\Sigma_\beta$ the lateral boundaries $\{x=\alpha(t)\}$ and $\{x=\beta(t)\}$ of $Q_T$. We also write
\begin{equation}\label{notation_bounds}
\abar:=\min_{[0,T]}\alpha,\qquad \alpha_*:=\max_{[0,T]}\alpha,\qquad \beta_*:=\min_{[0,T]}\beta,\qquad \bbar:=\max_{[0,T]}\beta,
\end{equation}
and $\alpha_0:=\alpha(0)$, $\beta_0:=\beta(0)$ (see Figure \ref{fig:fig1}). We consider the controlled Korteweg--de Vries (KdV) equation
\begin{equation}\label{nonlinear}
\begin{cases}
u_{t}+u_x+u_{x x x}+u u_{x}=\chi_{\omega(t)} f, & (x,t)\in Q_T, \\
u(\alpha(t), t)=0, \quad u(\beta(t), t)=0, \quad u_{x}(\beta(t), t)=0, & t \in (0,T), \\
u(x, 0)=u_{0}(x), & x \in D_{0},
\end{cases}
\end{equation}
where $u$ is the state, $f$ is the control and {$\chi_{\omega(t)}$ is the characteristic function of an interval $\omega(t)=(l_1(t),l_2(t))$, which may depend on $t$}. Throughout the paper we assume:
\smallskip

\noindent\textbf{(H1)} $\alpha,\beta\in C^2([0,T])$.

\noindent\textbf{(H2)} {$l_1,l_2\in C([0,T])$ and $\alpha(t)<l_1(t)<l_2(t)<\beta(t)$ for every $t\in[0,T]$.}
\smallskip

{\noindent Thus the control acts on the set
\[
\mathcal O_T:=\{(x,t):\ t\in(0,T),\ x\in\omega(t)\}\subset Q_T ,
\]
and $\chi_{\omega(t)}f$ stands for the function equal to $f$ on $\mathcal O_T$ and to $0$ elsewhere. Two particular cases are a fixed region, $l_1,l_2$ constant with $\alpha_*<l_1<l_2<\beta_*$, and a region attached to the moving domain, $\omega(t)=\{\alpha(t)+\ell(t)y:\ y\in\omega_0\}$ with $\omega_0\Subset(0,1)$ (see Section \ref{sec6}). By continuity and compactness, (H2) gives
\begin{equation}\label{eta0}
\eta_0:=\min_{t\in[0,T]}\min\big\{l_1(t)-\alpha(t),\ \beta(t)-l_2(t),\ l_2(t)-l_1(t)\big\}>0,
\end{equation}
and $\ell(t)\ge\ell_0:=\min_{[0,T]}\ell>0$.}
Since the equation in \eqref{nonlinear} is invariant under the translations $x\mapsto x-c$, we assume, without loss of generality, the normalization
\begin{equation}\label{normalization}
\abar=0,\qquad L:=\bbar ,
\end{equation}
so that $D_t\subset(0,L)$ for all $t\in[0,T]$ and $\ell_0\le \ell(t)\le L$.

When $\alpha\equiv0$ and $\beta\equiv L$, system \eqref{nonlinear} reduces to the system studied in \cite[Theorem 1.1]{capistrano2015internal}.

\subsection{Main results}
Our results are stated in the energy space
\[
\Y=C([0,T];L^2(D_t))\cap L^2(0,T;H^1(D_t)),
\]
whose precise definition, through the change of variables of Section \ref{sec2}, is given in \eqref{defY}. Our main result reads as follows.

\begin{theorem}\label{main}
Assume (H1)--(H2). Let $\bar u_0\in L^2(D_0)$ and let $\bar u\in\Y$ be the uncontrolled solution from Proposition \ref{prop_nonlinear_wp} with initial datum $\bar u_0$. Then there exists $\delta>0$ such that for any $u_0\in L^2(D_0)$ with $\|u_0-\bar u_0\|_{L^2(D_0)}\le\delta$, there exist a control $f\in L^2({\mathcal O_T})$ and a solution $u\in\Y$ of \eqref{nonlinear} such that
\[
u(\cdot,T)=\bar u(\cdot,T)\quad\text{in }D_T .
\]
Moreover, there is $C=C(T,\alpha,\beta,\omega(\cdot),\|\bar u\|_{\Y})$ such that
\[
\|f\|_{L^2({\mathcal O_T})}\le C\|u_0-\bar u_0\|_{L^2(D_0)}.
\]
{The constants $\delta$ and $C$ depend on $\alpha$, $\beta$ and $\omega(\cdot)$ only through $L=\max\beta$ (after the normalization \eqref{normalization}), $\ell_0$, $\eta_0$, $\|\alpha'\|_{L^\infty(0,T)}$, $\|\beta'\|_{L^\infty(0,T)}$ and the moduli of continuity of $l_1$ and $l_2$.}
\end{theorem}

Continuity of the observation endpoints suffices. The proof uses a smooth subinterval inside the observation region. Since the control may vanish on part of the time interval, (H2) can be weakened as follows.

\begin{corollary}\label{cor_meet}
Assume (H1). Let $l_1,l_2\in C([0,T])$ with $l_1<l_2$, set $\omega(t):=(l_1(t),l_2(t))$ and suppose that
\begin{equation}\label{meet}
\omega(t^*)\cap D_{t^*}\ne\emptyset\qquad\text{for some }t^*\in(0,T).
\end{equation}
Then the conclusion of Theorem \ref{main} holds, with a control $f\in L^2(Q_T)$ supported in $\{(x,t):\ x\in\omega(t)\cap D_t\}$.
\end{corollary}

The proof is given at the end of Section \ref{sec5}. Taking $\bar u\equiv0$, system \eqref{nonlinear} is locally null controllable in any time $T>0$.

\subsection{Novelty and strategy}\label{sec_novelty}
To the best of our knowledge, Theorem \ref{main} is the first controllability result for the KdV equation in a non-cylindrical domain. The proof follows \cite{capistrano2015internal}: a Carleman estimate, an observability inequality with an $L^2$ observation (the local terms $v_x,v_{xx}$ being removed by a bootstrap based on the smoothing effect), duality, and a Kakutani fixed point. The new ingredients are the following.

\begin{itemize}
\item \emph{A Carleman estimate in $Q_T$, global in time, with an observation region $\omega(t)$ which may move} (Theorem \ref{thm_carleman}). The integrations by parts in time are performed on $D_t$ by Reynolds' transport theorem, and $q_t=-\alpha'q_x$ on $\Sigma_\alpha$. The motion of the boundary produces exactly one new term (Lemma \ref{lem_identity}),
\[
3s\int_0^T \alpha'(t)\,\vf_x(\alpha(t),t)\,u_x^2(\alpha(t),t)\,dt,\qquad u=e^{-s\vf}q,
\]
of order $s\vf$, against $(s\vf)^3$ for the boundary term given by the monotonicity of the weight; it is absorbed for $s\ge C(1+\|\alpha'\|_\infty)^{1/2}$, so that \emph{no smallness on the speed of the boundaries is required}. The estimate contains the traces of $q_x,q_{xx}$ on $\Sigma_\alpha$, and the weight is simpler than in \cite{capistrano2015internal} (Lemma \ref{lem_psi}).
\item \emph{A reduction of the functional framework to the cylindrical case.} The change of variables
\[
y=\frac{x-\alpha(t)}{\beta(t)-\alpha(t)},\qquad \sigma=\int_0^t\frac{dr}{(\beta(r)-\alpha(r))^3}
\]
transforms the linearized system and its adjoint \emph{exactly} into \cite[(3.1)--(3.2)]{capistrano2015internal} on $(0,1)$, with a potential in the same class (Lemma \ref{lem_transf}), where the smoothing, bootstrap and compactness arguments are performed. Without the change of time the dispersion becomes $\ell(t)^{-3}$; in \cite{loyola2025} it is piecewise constant in $x$, and the interface terms are controlled by a monotonicity assumption, whereas here the moving-boundary term is controlled by the size of $s$.
\end{itemize}

We stress that Theorem \ref{main}, taken alone, does not require the full strength of Theorem \ref{thm_carleman}. In the variables $(y,\sigma)$ the control region becomes $\tilde\omega(\sigma)=\{(x-\alpha)/\ell:\ x\in\omega(t)\}$, which in general contains no fixed interval on the whole of $[0,T']$ (Figure \ref{fig:remark}), but does contain one on short time windows; combining this with \cite[Theorem 3.8]{capistrano2015internal} and a localization in time as in the proof of Corollary \ref{cor_meet} also gives Theorem \ref{main} (Remark \ref{rem_reduction}). What Theorem \ref{thm_carleman} provides in addition is an estimate on the whole interval $(0,T)$, in the physical variables, with the traces on the moving boundary and an explicit dependence on $\|\alpha'\|_\infty$; these are the features required by global-in-time questions such as inverse problems, observation from $\Sigma_\alpha$ or the cost of control (Section \ref{sec6}).

\subsection*{Organization of the paper} Section \ref{sec2} contains the change of variables, the properties of the linear problems {and the well-posedness of the uncontrolled nonlinear problem}, Section \ref{sec3} the Carleman estimate in $Q_T$, Section \ref{sec4} the observability inequality and the null controllability of the linearized system, and Section \ref{sec5} the proof of Theorem \ref{main}. Further comments are given in Section \ref{sec6}.

\section{Preliminaries}\label{sec2}

We transport the problem to a fixed rectangle by a change of variables in space \emph{and} time, which provides the functional framework and allows us to rely on \cite{capistrano2015internal} for the linear problems; the energy estimates are derived directly in $Q_T$.

\subsection{A change of variables}\label{subsec_cv}
Under {(H1)}, set
\begin{equation}\label{sigma}
\sigma(t):=\int_0^t \ell(r)^{-3}\,dr,\qquad T':=\sigma(T),\qquad
\Phi(x,t):=\Big(\frac{x-\alpha(t)}{\ell(t)},\ \sigma(t)\Big).
\end{equation}
Then $\Phi$ is a $C^2$-diffeomorphism from $\overline{Q_T}$ onto $\overline{Q'}$, where $Q':=(0,1)\times(0,T')$, with Jacobian determinant $\ell(t)^{-4}\in[L^{-4},\ell_0^{-4}]$.
We denote by $t(\sigma)$ the inverse of $\sigma(t)$, and, for a function $g$ defined on $Q_T$, by $g\sh:=g\circ\Phi^{-1}$, so that
\[
g(x,t)=g\sh(y,\sigma),\qquad y=\frac{x-\alpha(t)}{\ell(t)},\quad \sigma=\sigma(t).
\]
Functions of $t$ only (such as $\ell,\alpha',\ell'$) are tacitly regarded as functions of $\sigma$ through $t=t(\sigma)$. By the chain rule,
\begin{equation}\label{chain}
\partial_x^k g=\ell^{-k}\,\partial_y^k g\sh,\qquad
\partial_t g=\ell^{-3}\partial_\sigma g\sh-\frac{\alpha'+\ell' y}{\ell}\,\partial_y g\sh .
\end{equation}
Since for fixed $t$ the map $x\mapsto y$ is affine with slope $\ell(t)^{-1}\in[L^{-1},\ell_0^{-1}]$, we have, for every $r\in[0,3]$ and some $C=C(r,\ell_0,L)$,
\begin{equation}\label{equivnorms}
C^{-1}\|g(\cdot,t)\|_{H^r(D_t)}\le \|g\sh(\cdot,\sigma(t))\|_{H^r(0,1)}\le C\|g(\cdot,t)\|_{H^r(D_t)},
\end{equation}
(for integer $r$ this follows from \eqref{chain}, and for non-integer $r$ by interpolation), and
\begin{equation}\label{equivL2}
\ii |g|^2\,dxdt=\int_0^{T'}\!\!\!\int_0^1 \ell^4\,|g\sh|^2\,dyd\sigma .
\end{equation}

\subsection{Function spaces}\label{subsec_fs} We set 
\begin{gather}
Y(Q'):=C([0,T'];L^2(0,1))\cap L^2(0,T';H^1(0,1)),\nonumber\\
E(Q'):=Y(Q')\cap H^1(0,T';H^{-2}(0,1)),\nonumber\\
\Y:=\{g:\ g\sh\in Y(Q')\},\qquad \|g\|_{\Y}:=\|g\sh\|_{Y(Q')},\label{defY}\\
Z(Q'):=L^\infty(0,T';L^2(0,1))\cap L^2(0,T';H^1(0,1)),\nonumber\\
\E:=\{g:\ g\sh\in E(Q')\},\qquad \|g\|_{\E}:=\|g\sh\|_{Y(Q')}+\|g\sh\|_{H^1(0,T';H^{-2}(0,1))},\label{defE}
\end{gather}
We use the sum of the two displayed norms on $Z(Q')$ and its restriction on $Y(Q')$. For potentials we set
\[
\Pot:=\{\xi:\ \xi\sh\in Z(Q')\},\qquad \|\xi\|_{\Pot}:=\|\xi\sh\|_{Z(Q')}.
\]
By \eqref{equivnorms},
\[
\|g\|_{\Y}\simeq \sup_{t\in[0,T]}\|g(t)\|_{L^2(D_t)}+\Big(\int_0^T\|g(t)\|_{H^1(D_t)}^2dt\Big)^{1/2}.
\]
In the sequel we use the notation
\[
\|g\|_{L^p(0,T;H^r(D_t))}:=\big\|\,\|g(t)\|_{H^r(D_t)}\big\|_{L^p(0,T)}.
\]
Following \cite{capistrano2015internal}, we denote by $Y_\nu=(Y_0,Y_1)_{[\nu]}$ and $X_\nu=(X_0,X_1)_{[\nu]}$, $0\le\nu\le1$, the complex interpolation spaces between
\[
\begin{gathered}
Y_0=L^2(Q')\cap C([0,T'];H^{-1}(0,1)),\quad Y_1=L^2(0,T';H^4(0,1))\cap C([0,T'];H^3(0,1)),\\
X_0=L^2(0,T';H^{-2}(0,1)),\qquad X_1=L^2(0,T';H^2_0(0,1)).
\end{gathered}
\]
Recall that
\[
Y_{1/4}=Y(Q'),\quad X_{1/2}=L^2(Q'),\quad Y_{1/2}=L^2(0,T';H^2(0,1))\cap C([0,T'];H^1(0,1)).
\]
Finally, since $|D_t|\ge\ell_0$, there is $C_0=C_0(\ell_0)$ such that
\begin{equation}\label{sobolev}
\|g\|_{L^\infty(D_t)}\le C_0\|g\|_{H^1(D_t)}\qquad\forall g\in H^1(D_t),\ \forall t\in[0,T].
\end{equation}

\subsection{The linear problems}\label{subsec_lin}
Given $\xi\in\Pot$, we consider the linearized forward problem
\begin{equation}\label{lin_forward}
\begin{cases}
q_t+q_x+(\xi q)_x+q_{xxx}=F, & (x,t)\in Q_T,\\
q(\alpha(t),t)=q(\beta(t),t)=q_x(\beta(t),t)=0, & t\in(0,T),\\
q(x,0)=q_0(x), & x\in D_0,
\end{cases}
\end{equation}
and the adjoint (backward) problem
\begin{equation}\label{adjoint}
\begin{cases}
-v_t-v_x-\xi v_x-v_{xxx}=0, & (x,t)\in Q_T,\\
v(\alpha(t),t)=v(\beta(t),t)=v_x(\alpha(t),t)=0, & t\in(0,T),\\
v(x,T)=v_T(x), & x\in D_T.
\end{cases}
\end{equation}
The pure Airy problem, $q_t+q_{xxx}=F$, with the boundary conditions of \eqref{lin_forward} corresponds to $\xi\equiv-1$.

\begin{lemma}[Transformation of the linear problems]\label{lem_transf}
Let $\xi\in\Pot$ and set
\begin{equation}\label{zeta}
\zeta(y,\sigma):=\ell^2\big(1-\alpha'-\ell' y+\xi\sh(y,\sigma)\big),\qquad (y,\sigma)\in Q'.
\end{equation}
Then $\zeta\in Z(Q')$ and $\|\zeta\|_{Z(Q')}\le C(1+\|\xi\|_{\Pot})$, where $C$ depends only on $T,\ell_0,L,\|\alpha'\|_\infty$ and $\|\beta'\|_\infty$. If $\xi\in\Y$, then $\zeta\in Y(Q')$. Moreover, for smooth functions:
\begin{enumerate}
\item[(a)] $q$ solves \eqref{lin_forward} if and only if $\tilde q:=\ell\, q\sh$ solves
\begin{equation}\label{transf_forward}
\begin{cases}
\tilde q_\sigma+\tilde q_{yyy}+(\zeta\tilde q)_y=\ell^4F\sh, & (y,\sigma)\in Q',\\
\tilde q(0,\sigma)=\tilde q(1,\sigma)=\tilde q_y(1,\sigma)=0, & \sigma\in(0,T'),\\
\tilde q(y,0)=\ell(0)\,q_0(\alpha_0+\ell(0)y), & y\in(0,1);
\end{cases}
\end{equation}
\item[(b)] $v$ solves \eqref{adjoint} if and only if $\hat v:=v\sh$ solves
\begin{equation}\label{transf_adjoint}
\begin{cases}
-\hat v_\sigma-\hat v_{yyy}-\zeta\hat v_y=0, & (y,\sigma)\in Q',\\
\hat v(0,\sigma)=\hat v(1,\sigma)=\hat v_y(0,\sigma)=0, & \sigma\in(0,T'),\\
\hat v(y,T')=v_T(\alpha(T)+\ell(T)y), & y\in(0,1).
\end{cases}
\end{equation}
\end{enumerate}
{More generally, $-v_t-v_x-\xi v_x-v_{xxx}=g$ in $Q_T$ if and only if $-\hat v_\sigma-\hat v_{yyy}-\zeta\hat v_y=\ell^3g\sh$ in $Q'$.}
\end{lemma}

\begin{proof}
The claim on $\zeta$ is clear, since $\ell^2(1-\alpha'-\ell'y)\in C([0,T'];C^\infty([0,1]))$. Let $w:=q\sh$. By \eqref{chain},
\[
q_t+q_x+(\xi q)_x+q_{xxx}=\ell^{-3}\Big(w_\sigma+w_{yyy}+\ell^2(1-\alpha'-\ell'y)w_y+\ell^2(\xi\sh w)_y\Big).
\]
Since $\ell^2(1-\alpha'-\ell'y)w_y=(\ell^2(1-\alpha'-\ell'y)w)_y+\ell^2\ell' w$, we obtain $w_\sigma+w_{yyy}+(\zeta w)_y+\ell^2\ell'w=\ell^3F\sh$. Now $d\ell/d\sigma=\ell^3\ell'$, so that $\tilde q=\ell w$ satisfies $\tilde q_\sigma=\ell w_\sigma+\ell^3\ell' w$, and (a) follows. For (b), with $\hat v=v\sh$, \eqref{chain} gives
\[
-v_t-v_x-\xi v_x-v_{xxx}=\ell^{-3}\Big(-\hat v_\sigma-\hat v_{yyy}-\ell^2(1-\alpha'-\ell'y+\xi\sh)\hat v_y\Big).
\]
The boundary conditions are clearly preserved.
\end{proof}

The transformation preserves the duality pairing,
$\int_{D_t}qv\,dx=\int_0^1\tilde q\hat v\,dy$. We define energy solutions of
\eqref{lin_forward} and \eqref{adjoint} by the integral formulations of
\eqref{transf_forward} and \eqref{transf_adjoint} for the corresponding Airy
operators on $(0,1)$. This encodes the boundary conditions in their generator
domains. The construction below also applies when the potential is only
measurable in time.

\begin{proposition}[Well-posedness and duality]\label{prop_wp}
Let $\xi\in\Pot$. For $q_0\in L^2(D_0)$ and $F\in L^1(0,T;L^2(D_t))$,
problem \eqref{lin_forward} has a unique solution $q\in\Y$. For
$v_T\in L^2(D_T)$ and $g\in L^1(0,T;L^2(D_t))$, problem \eqref{adjoint} with
right-hand side $g$ has a unique solution $v\in\Y$. These solutions satisfy
\begin{equation}\label{duality}
\int_{D_T}q(x,T)v_T(x)\,dx-\int_{D_0}q_0(x)v(x,0)\,dx
=\ii(Fv-qg)\,dxdt .
\end{equation}
More generally, for every $\tilde q_0\in L^2(0,1)$ and
$G\in X_{1/4}\cup L^1(0,T';L^2(0,1))$, the forward problem
\eqref{transf_forward} with source $G$ and initial datum $\tilde q_0$
has a unique solution $\tilde q\in Y(Q')$ with
\begin{equation}\label{lip}
\|\tilde q\|_{Y(Q')}\le C\big(\|\tilde q_0\|_{L^2(0,1)}+\|G\|\big).
\end{equation}
Here $\|G\|$ is taken in its indicated source space and $C$ depends on $T'$
and $\|\zeta\|_{L^\infty(0,T';L^2(0,1))}$.
\end{proposition}

\begin{proof}
On a time interval $J$ of length $h$, the Airy estimates of
\cite[Propositions 2.1 and 2.2]{capistrano2015internal} apply to the backward
problem and, by reversing space and time, to the forward problem. The
homogeneous Airy bound holds with either orientation and the source bounds
are uniform on subintervals of $(0,T')$, by extending the source by zero.

For the forward problem, the perturbation is $(\zeta w)_y$. The embedding
$\|w\|_{L^2(J;L^\infty)}\le Ch^{1/4}\|w\|_{Y(J)}$ follows from the
one-dimensional inequality $\|w\|_\infty^2\le C\|w\|_2\|w\|_{H^1}$, where
$Y(J)$ denotes $Y(Q')$ on $J$. Hence
\[
\|(\zeta w)_y\|_{L^2(J;H^{-1})}
\le Ch^{1/4}\|\zeta\|_{L^\infty(J;L^2)}\|w\|_{Y(J)}.
\]
The Airy solution map with source $G-(\zeta w)_y$ is an affine contraction
for $h$ small. Concatenating the solutions and their estimates gives
\eqref{lip}. For the backward problem, use the source
$\ell^3g\sh+\zeta w_y$ and the bound
\[
\|\zeta w_y\|_{L^1(J;L^2)}
\le Ch^{1/4}\|\zeta\|_{Z(Q')}\|w\|_{Y(J)}.
\]
Solving successively backward gives existence, uniqueness and an energy-space
bound depending on $T'$ and $\|\zeta\|_{Z(Q')}$.

For smooth coefficients and compatible data, Reynolds' formula and
integration by parts in $x$ give
\[
\frac{d}{dt}\int_{D_t}qv\,dx
=\int_{D_t}(Fv-qg)\,dx+\big[q_xv_x\big]_{\alpha(t)}^{\beta(t)}
=\int_{D_t}(Fv-qg)\,dx .
\]
Here $q=v=0$ at both endpoints, $q_x=0$ at $\beta(t)$, and $v_x=0$ at
$\alpha(t)$. After integration, \eqref{duality} follows for energy solutions
by the density and continuity argument below.
\end{proof}

\begin{remark}[Approximation of energy solutions]\label{rem_potential}
In fixed variables, smooth $\xi\sh$ first in space with the Neumann heat
semigroup and then in time by convolution after reflection. This gives
smooth potentials $\xi_n\sh$ converging to $\xi\sh$ in $L^2(0,T';H^1(0,1))$,
with $\|\xi_n\sh\|_{L^\infty(L^2)}\le\|\xi\sh\|_{L^\infty(L^2)}$.
For compatible smooth data the transformed solutions are classical,
by the constant-domain argument used in Lemma \ref{lem_reg}(ii).
For general data, convergence follows from the contraction bounds and the
product estimates for the differences. In particular, for
$w\in Y(Q')$ and $a\in L^2(0,T';H^1(0,1))$,
\[
\|(aw)_y\|_{L^1(0,T';L^2)}
 +\|a w_y\|_{L^1(0,T';L^2)}
\le C\|a\|_{L^2(0,T';H^1)}\|w\|_{Y(Q')}.
\]
Thus replacing $\xi$ by $\xi_n$ and approximating the data gives convergence
in the energy space in both time orientations. This justifies
\eqref{duality} and permits the use of smooth solutions for the energy
estimates below.
\end{remark}

Since $uu_x=(\xi u)_x$ with $\xi=u/2$, we say accordingly that $u\in\Y$ is a \emph{solution of the nonlinear problem} \eqref{nonlinear} if $u$ is the solution of \eqref{lin_forward} with $\xi=u/2$ (which belongs to $\Y$), $F=\chi_{\omega(t)} f$ and $q_0=u_0$.
\smallskip

{
The trajectories $\bar u$ of Theorem \ref{main} exist for every initial datum in $L^2(D_0)$; this is the content of the next proposition. Explicit examples in a translating domain are given in Section \ref{sec6}.

\begin{proposition}[Global well-posedness of the uncontrolled problem]\label{prop_nonlinear_wp}
Assume (H1). For every $u_0\in L^2(D_0)$, problem \eqref{nonlinear} with $f=0$ has a unique solution $\bar u\in\Y$. Moreover,
\begin{equation}\label{apriori}
\|\bar u(t)\|_{L^2(D_t)}\le\|u_0\|_{L^2(D_0)}\quad (t\in[0,T]),
\end{equation}
and
\begin{equation}\label{apriori2}
	\int_0^T\|\bar u_x(t)\|^2_{L^2(D_t)}\,dt\le C\big(1+\|u_0\|^2_{L^2(D_0)}\big)\|u_0\|^2_{L^2(D_0)},
\end{equation}
with $C=C(T,L,\ell_0)$.
\end{proposition}

\begin{proof}
\emph{Local existence and uniqueness.} In the variables $(y,\sigma)$ of Lemma \ref{lem_transf}, with $\tilde u:=\ell u\sh$, the equation in \eqref{nonlinear} with $f=0$ reads (since $\ell^4(uu_x)\sh=\ell\,\tilde u\tilde u_y$)
\[
\tilde u_\sigma+\tilde u_{yyy}+(\zeta_1\tilde u)_y=-\ell\,\tilde u\tilde u_y,\qquad \zeta_1:=\ell^2(1-\alpha'-\ell'y),
\]
with the boundary and initial conditions of \eqref{transf_forward}. For $z\in Y_{1/4}$ on $(0,\tau)$, $0<\tau\le T'$, we have
\[
\|\ell\,zz_y\|_{L^1(0,\tau;L^2(0,1))}\le L\|z\|_{L^2(0,\tau;L^\infty(0,1))}\|z_y\|_{L^2(0,\tau;L^2(0,1))}\le C\tau^{1/4}\|z\|^2_{Y_{1/4}(0,\tau)},
\]
where we used $\|g\|^2_{L^\infty(0,1)}\le C\|g\|_{L^2(0,1)}\|g\|_{H^1(0,1)}$. Hence, by Proposition \ref{prop_wp} (with $\xi\equiv0$, so that the potential is $\zeta_1$), the map $z\mapsto\tilde u$, where $\tilde u$ is the solution of the linear problem with source $-\ell zz_y$ and initial datum $\ell(0)u_0(\alpha_0+\ell(0)\,\cdot\,)$, is a contraction on a suitable ball of $Y_{1/4}(0,\tau)$ for $\tau$ small depending on $\|u_0\|_{L^2(D_0)}$ and the bounds on the geometry in Lemma \ref{lem_transf}. This gives a solution on $(0,\tau)$. If $u_1,u_2\in\Y$ are two solutions on $(0,T)$, then $q:=u_1-u_2$ solves \eqref{lin_forward} with $\xi=\frac12(u_1+u_2)\in\Y$, $F=0$ and $q_0=0$, since $u_1u_{1,x}-u_2u_{2,x}=(\xi q)_x$; by the uniqueness part of Proposition \ref{prop_wp}, $q=0$.
\smallskip
\emph{A priori estimates.} Work on an interval on which the energy
solution has been constructed. Apply Remark \ref{rem_potential} to the
linear equation with potential $u/2$ and take the approximating sources to
be zero. The solutions converge in $\Y$ and the products in the weighted
energy identities converge in $L^1$ in time. For example, the term
$\int_{D_t}m\xi_nu_nu_{n,x}\,dx$ converges in $L^1$ since $H^1(D_t)$
embeds uniformly in $L^\infty(D_t)$, and the other factors converge in
$L^\infty(L^2)$ and $L^2(L^2)$. Dropping the nonnegative boundary terms
before taking the limit, the multipliers $u$ and $(1+x)u$ give
\[
\begin{aligned}
\|u(t)\|^2_{L^2(D_t)}&\le\|u_0\|^2_{L^2(D_0)},\\
\frac12\int_{D_t}(1+x)u^2\,dx+\frac32\int_0^t\|u_x(r)\|^2_{L^2(D_r)}\,dr
&\le\frac12\int_{D_0}(1+x)u_0^2\,dx\\
&\quad+\int_0^t\int_{D_r}\Big(\frac12u^2+\frac13u^3\Big)dx\,dr .
\end{aligned}
\]
The first inequality gives \eqref{apriori}. By \eqref{sobolev}, $\frac13\int_{D_t}|u|^3\le\frac12\|u_x(t)\|^2_{L^2(D_t)}+C\big(\|u(t)\|^3_{L^2(D_t)}+\|u(t)\|^4_{L^2(D_t)}\big)$, and \eqref{apriori2} follows after integration over $(0,T)$.
\smallskip
\emph{Global existence.} The local existence time is bounded from below uniformly in the starting time $t_0$ by the geometry bounds and \eqref{apriori}. Iterating the local construction gives the solution up to $t=T$.
\end{proof}
}

We shall repeatedly use Reynolds' transport theorem in the following form: if $G$ and $G_t$ are continuous on $\overline{Q_T}$, then
\begin{equation}\label{reynolds}
\ii G_t\,dxdt=\Big[\int_{D_t}G\,dx\Big]_{t=0}^{t=T}-\int_0^T\big(G(\beta(t),t)\beta'(t)-G(\alpha(t),t)\alpha'(t)\big)dt.
\end{equation}

\begin{lemma}[Energy estimates]\label{lem_energy}
Let $\xi\in\Pot$. There is a constant $C=C(T,L,\ell_0,\|\xi\|_{L^2(0,T;H^1(D_t))})$, nondecreasing in its last argument, such that:
\begin{enumerate}
\item[(i)] the solution of \eqref{lin_forward} satisfies
\begin{equation}\label{energy_forward}
\begin{aligned}
\sup_{t\in[0,T]}\|q(t)\|^2_{L^2(D_t)}
  +\int_0^T\|q_x(t)\|^2_{L^2(D_t)}\,dt
&\le C\big(\|q_0\|^2_{L^2(D_0)}\\
&\qquad+\|F\|^2_{L^1(0,T;L^2(D_t))}\big).
\end{aligned}
\end{equation}
\item[(ii)] the solution of \eqref{adjoint}, with the first equation replaced by $-v_t-v_x-\xi v_x-v_{xxx}=g$, where $g\in L^1(0,T;L^2(D_t))$, satisfies, for all $0\le t_1\le t_2\le T$,
\begin{equation}\label{energy_adjoint}
\|v(t_1)\|^2_{L^2(D_{t_1})}+\int_{t_1}^{t_2}\|v_x(t)\|^2_{L^2(D_t)}dt\le C\Big(\|v(t_2)\|^2_{L^2(D_{t_2})}+\|g\|^2_{L^1(t_1,t_2;L^2(D_t))}\Big).
\end{equation}
\end{enumerate}
\end{lemma}

\begin{proof}
By Remark \ref{rem_potential}, it suffices to prove the estimates for smooth coefficients and compatible data. The estimates then pass to the limit in the energy space. Let $m\in C^\infty([0,L])$. Since $q=0$ on $\Sigma_\alpha\cup\Sigma_\beta$, \eqref{reynolds} gives
\[
\frac{d}{dt}\,\frac12\int_{D_t}mq^2\,dx=\int_{D_t}mqq_t\,dx.
\]
Integrating by parts and using $q=0$ on $\Sigma_\alpha\cup\Sigma_\beta$, $q_x=0$ on $\Sigma_\beta$,
\[
\int_{D_t}m\,q\,q_{xxx}\,dx=-\frac12\int_{D_t}m'''q^2dx+\frac32\int_{D_t}m'q_x^2dx+\frac12m(\alpha(t))q_x^2(\alpha(t),t),
\]
and, in the same way,
\[
\int_{D_t}mqq_x\,dx=-\frac12\int_{D_t}m'q^2\,dx,\qquad -\int_{D_t}mq(\xi q)_x\,dx=\int_{D_t}(m'\xi q^2+m\xi qq_x)\,dx.
\]
Choosing $m(x)=1+x$ we obtain
\[
\begin{gathered}
\frac{d}{dt}\frac12\int_{D_t}(1+x)q^2dx+\frac32\int_{D_t}q_x^2dx+\frac12(1+\alpha(t))q_x^2(\alpha(t),t)\\
=\frac12\int_{D_t}q^2+\int_{D_t}\xi q^2+\int_{D_t}(1+x)\xi qq_x+\int_{D_t}(1+x)Fq .
\end{gathered}
\]
By \eqref{sobolev},
\[
\Big|\int_{D_t}\xi q^2\,dx+\int_{D_t}(1+x)\xi qq_x\,dx\Big|\le \frac12\|q_x\|^2_{L^2(D_t)}+C\big(1+\|\xi(t)\|^2_{H^1(D_t)}\big)\|q\|^2_{L^2(D_t)},
\]
and (i) follows from Gronwall's lemma, since $1\le 1+x\le 1+L$ on $D_t$. Similarly, (ii) follows from the backward Gronwall lemma, with $m(x)=1+L-x$, $v=0$ on $\Sigma_\alpha\cup\Sigma_\beta$ and $v_x=0$ on $\Sigma_\alpha$.
\end{proof}

Note that in the computations above the motion of the boundary does not produce any additional term, because the boundary terms coming from \eqref{reynolds} are multiplied by $q^2$ or $v^2$, which vanish on $\Sigma_\alpha\cup\Sigma_\beta$.

\begin{lemma}[Smoothing and regularity]\label{lem_reg}
{ We have the following results:}
\begin{enumerate}
\item[(i)] Let $F\in L^2(Q_T)$. The solution $p$ of
\begin{equation}\label{airy_zero}
\begin{cases}
p_t+p_{xxx}=F, & (x,t)\in Q_T,\\
p(\alpha(t),t)=p(\beta(t),t)=p_x(\beta(t),t)=0, & t\in(0,T),\\
p(x,0)=0, & x\in D_0,
\end{cases}
\end{equation}
satisfies
\[
\begin{gathered}
p\in L^2(0,T;H^2(D_t))\cap C([0,T];H^1(D_t)),\\
\|p\|_{L^2(0,T;H^2(D_t))}+\sup_{t}\|p(t)\|_{H^1(D_t)}\le C\|F\|_{L^2(Q_T)} .
\end{gathered}
\]
\item[(ii)] Let
\[
\mathcal D:=\{g\in H^3(0,1):\ g(0)=g(1)=g'(1)=0\}.
\]
If $q_0(\alpha(0)+\ell(0)\,\cdot\,)\in\mathcal D$ and $F\sh\in C^1([0,T'];L^2(0,1))$, then the solution of
\begin{equation}\label{airy}
\begin{cases}
q_t+q_{xxx}=F, & (x,t)\in Q_T,\\
q(\alpha(t),t)=q(\beta(t),t)=q_x(\beta(t),t)=0, & t\in(0,T),\\
q(x,0)=q_0(x), & x\in D_0,
\end{cases}
\end{equation}
satisfies
\[
q\sh\in C([0,T'];\mathcal D)\cap C^1([0,T'];L^2(0,1)).
\]
\end{enumerate}
\end{lemma}

\begin{proof}
(i) By Lemma \ref{lem_transf}(a) with $\xi\equiv-1$, $\tilde p=\ell p\sh$ solves the Airy problem $\tilde p_\sigma+\tilde p_{yyy}=G-(\zeta_0\tilde p)_y$, $\tilde p(\cdot,0)=0$, with the boundary conditions of \eqref{transf_forward}, where
\[
G=\ell^4F\sh\in L^2(Q')=X_{1/2},\qquad \zeta_0:=\ell^2(-\alpha'-\ell'y)\in C([0,T'];C^\infty([0,1])).
\]
By \cite[Proposition 2.4]{capistrano2015internal} (after the change of variables $(y,\sigma)\mapsto(1-y,T'-\sigma)$), the solution map $\mathcal S$ of the Airy problem with zero initial datum is continuous and causal from $X_{1/2}$ into $Y_{1/2}$. Since $\|(\zeta_0\tilde p)_y\|_{L^2((0,1)\times(0,\tau))}\le C\tau^{1/2}\|\tilde p\|_{Y_{1/2}(0,\tau)}$, the operator $\mathcal K\tilde p:=-\mathcal S((\zeta_0\tilde p)_y)$ satisfies
\[
\|\mathcal K\tilde p\|^2_{Y_{1/2}(0,\tau)}\le C\int_0^\tau\|\tilde p\|^2_{Y_{1/2}(0,r)}\,dr,\qquad\text{hence}\qquad \|\mathcal K^n\|_{\mathcal L(Y_{1/2})}\le \frac{(CT')^{n/2}}{\sqrt{n!}},
\]
so that $\tilde p=(I-\mathcal K)^{-1}\mathcal SG$ and $\|\tilde p\|_{Y_{1/2}}\le C\|G\|_{L^2(Q')}$. The conclusion follows from \eqref{equivnorms}.

(ii) In fixed variables the generator is
$A(\sigma)w=-w_{yyy}-(\zeta_0 w)_y$ on $\mathcal D$, with source
$\ell^4 F\sh\in C^1([0,T'];L^2(0,1))$. More generally, this argument
works with any $\zeta\in C^1([0,T'];W^{1,\infty}(0,1))$ replacing
$\zeta_0$. Integration by parts gives
\[
(A(\sigma)w,w)=-\tfrac12|w_y(0)|^2
  -\tfrac12\int_0^1\zeta_y w^2\,dy.
\]
The adjoint has the complementary Neumann condition and the upper bound
$\tfrac12\|\zeta_y\|_\infty\|w\|_2^2$ for its quadratic form as well.
The first-order terms are relatively bounded with relative bound zero
with respect to the Airy generators, by interpolation on their $H^3$
domains. Thus the resolvent factorization gives surjectivity for large
positive resolvent parameter, uniformly in $\sigma$. The generators in both time orientations have a
common exponential growth bound in the same $L^2$ norm, hence form
stable families. Their time dependence is $C^1$ as operators
from the respective fixed graph domains to $L^2(0,1)$.
Kato's theorem for stable families with a common domain
\cite[Chapter 5, Theorems 4.8 and 5.2]{pazy} gives the classical solutions.
\end{proof}

\section{A Carleman estimate in the non-cylindrical domain}\label{sec3}

This section contains the main new ingredient of the paper: a weight adapted to the moving domain, the Carleman estimate, the exact identity where the motion of the boundary appears, and, by reflection, the estimate for the adjoint system with a potential.

{
In this section we assume, besides (H1) and \eqref{normalization}, that the endpoints of the control region are of class $C^2$:

\smallskip
\noindent\textbf{(H2$'$)} $l_1,l_2\in C^2([0,T])$ and $\alpha(t)<l_1(t)<l_2(t)<\beta(t)$ for every $t\in[0,T]$.
\smallskip

\noindent We write $\ell_\omega(t):=l_2(t)-l_1(t)$, and $\eta_0$ is given by \eqref{eta0}. The general case of (H2), with continuous endpoints, is reduced to (H2$'$) by the following observation: the control region only needs to \emph{contain} a region on which the Carleman estimate holds.

\begin{lemma}\label{lem_regul}
Assume (H2). There exist $m_1,m_2\in C^\infty([0,T])$ such that, for every $t\in[0,T]$,
\[
l_1<m_1<m_2<l_2,\qquad m_1-\alpha\ge\eta_0,\qquad \beta-m_2\ge\eta_0,\qquad m_2-m_1\ge\frac{\eta_0}{4}.
\]
In particular $(m_1,m_2)$ satisfies $(H2')$, and its constant \eqref{eta0} is at least $\eta_0/4$. The norms $\|m_i'\|_{L^\infty(0,T)}$ and $\|m_i''\|_{L^\infty(0,T)}$ depend only on $L$, $\eta_0$ and the moduli of continuity of $l_1$ and $l_2$.
\end{lemma}

\begin{proof}
Let $g_1:=l_1+\frac{\eta_0}{4}$, $g_2:=l_2-\frac{\eta_0}{4}$, extended by constants outside $[0,T]$, and $m_i:=g_i*\varrho_\eps$, where $\varrho_\eps$ is a standard mollifier supported in $(-\eps,\eps)$. By uniform continuity we may fix $\eps>0$, depending only on $\eta_0$ and on the moduli of continuity of $l_1,l_2$, such that $|m_i-g_i|\le\frac{\eta_0}{8}$ on $[0,T]$. Then $l_1+\frac{\eta_0}{8}\le m_1\le l_1+\frac{3\eta_0}{8}$ and $l_2-\frac{3\eta_0}{8}\le m_2\le l_2-\frac{\eta_0}{8}$, which gives the inequalities by \eqref{eta0}, and $|m_i^{(k)}|\le L\eps^{-k}\|\varrho_1^{(k)}\|_{L^1}$ for $k=1,2$.
\end{proof}

Since controls supported in $\{x\in(m_1(t),m_2(t))\}$ are supported in $\mathcal O_T$, in Sections \ref{sec3}--\ref{sec5} we may and do assume (H2$'$), replacing $(l_1,l_2)$ by $(m_1,m_2)$; the constants then depend on $\omega(\cdot)$ only through $\eta_0$ and the moduli of continuity of $l_1,l_2$.
}

\subsection{The weight function}\label{subsec_weight}
The weight is built on the fixed interval $[\abar,\bbar]=[0,L]$ which contains all the sections $D_t$, so that its monotonicity near the endpoints holds at every time, whatever the motion of the boundary. {When the control region moves, the weight depends on $t$ through $\omega(t)$; its time derivatives enter the lower order terms of the Carleman estimate, and we keep track of them in \eqref{psi_bounds}.}

{
\begin{lemma}\label{lem_psi}
Assume $(H2')$ and \eqref{normalization}. There exists a function $\psi:[0,L]\times[0,T]\to\R$, with $\partial_t^i\partial_x^j\psi$ continuous on $[0,L]\times[0,T]$ for $i\le2$ and all $j\ge0$, such that
\begin{gather}
\psi>0\ \text{ in }[0,L]\times[0,T];\label{psi1}\\
\begin{gathered}
\psi_x\le-1\ \text{ on }[0,l_1(t)],\qquad
\psi_x\ge1\ \text{ on }[l_2(t),L],\\
\psi_{xx}=-1\ \text{ on }[0,L]\setminus\omega(t),\qquad t\in[0,T];
\end{gathered}\label{psi2}\\
\max_{[0,L]\times[0,T]}\psi<\frac76\min_{[0,L]\times[0,T]}\psi ;\label{psi3}\\
\psi_t(x,t)=0\quad\text{for }x\in[0,l_1(t)],\ t\in[0,T].\label{psi4}
\end{gather}
Moreover, for every $j\le6$ there is a constant $C_\psi>0$, depending only on $L$, $\eta_0$, $\|l_i'\|_{L^\infty(0,T)}$ and $\|l_i''\|_{L^\infty(0,T)}$ ($i=1,2$), such that
\begin{equation}\label{psi_bounds}
|\partial_x^j\psi|+|\partial_t\partial_x^j\psi|+|\partial_t^2\partial_x^j\psi|\le C_\psi\qquad\text{in }[0,L]\times[0,T].
\end{equation}
If $l_1$ and $l_2$ are constant, $\psi$ does not depend on $t$.
\end{lemma}

\begin{proof}
Fix $\chi_0\in C^\infty(\R)$ nondecreasing with $\chi_0=0$ on $(-\infty,\frac14]$ and $\chi_0=1$ on $[\frac34,\infty)$, and set
\[
\begin{gathered}
\rho(r,t):=\frac{r-l_1(t)}{\ell_\omega(t)},\qquad \chi(r,t):=\chi_0\big(\rho(r,t)\big),\\
\psi(x,t):=K-x-\frac{x^2}{2}+(L+2)\int_0^x\chi(r,t)\,dr,
\end{gathered}
\]
where $K>0$ is chosen below. By (H2$'$), $\rho$ is of class $C^2$ in $t$ and $C^\infty$ in $r$, so that $\psi$ has the stated regularity.
\smallskip
\emph{Sign conditions.} Since $\chi(\cdot,t)=0$ on $[0,\,l_1(t)+\frac14\ell_\omega(t)]$ and $\chi(\cdot,t)=1$ on $[l_2(t)-\frac14\ell_\omega(t),\,L]$, we have $\psi_x=-1-x$ on the first interval and $\psi_x=L+1-x$ on the second one, with $\psi_{xx}=-1$ on both, which gives \eqref{psi2}, and $\partial_t\chi=0$ on the first one, which gives \eqref{psi4}.
\smallskip

\emph{Choice of $K$.} Since $0\le\int_0^x\chi(r,t)\,dr\le x$, the oscillation of $\psi$ on $[0,L]\times[0,T]$ is at most $\Lambda_L:=(L+2)L+L+\frac{L^2}{2}$, independently of $K$ and $t$. Take $K:=8\Lambda_L$. Then $\min\psi\ge K-L-\frac{L^2}{2}>7\Lambda_L$, which gives \eqref{psi1} and $\max\psi\le\min\psi+\Lambda_L<\frac76\min\psi$, i.e. \eqref{psi3}.
\smallskip

\emph{Bounds.} For $j\ge1$ we have $\partial_r^j\chi=\chi_0^{(j)}(\rho)\,\ell_\omega^{-j}$ and
\[
\begin{gathered}
\partial_t\rho=-\frac{l_1'+\rho\,\ell_\omega'}{\ell_\omega},\qquad
\partial_t^2\rho=-\frac{l_1''+\rho\,\ell_\omega''+2\,\partial_t\rho\,\ell_\omega'}{\ell_\omega},\\
\partial_r\partial_t\rho=-\frac{\ell_\omega'}{\ell_\omega^{2}},\qquad \partial_r^2\partial_t\rho=0,
\end{gathered}
\]
and for $j\ge1$, $\chi_0^{(j)}(\rho)\ne0$ only if $\rho\in[\frac14,\frac34]$, where these quantities are bounded in terms of $\eta_0$, $\|l_i'\|_\infty$, $\|l_i''\|_\infty$. Differentiating $\partial_t\chi=\chi_0'(\rho)\partial_t\rho$ and $\partial_t^2\chi=\chi_0''(\rho)(\partial_t\rho)^2+\chi_0'(\rho)\partial_t^2\rho$ in $r$ gives $|\partial_t^i\partial_r^j\chi|\le C$ for $i\le2$, hence \eqref{psi_bounds}. If $l_1,l_2$ are constant, $\psi$ does not depend on $t$.
\end{proof}
}

\begin{figure}[ht]
\centering
\scalebox{0.58}{%
\begin{tikzpicture}[>=stealth]
\begin{scope}
\fill[red!18] (2.100,0) rectangle (3.500,5);
\fill[red!32] (3.850,0) rectangle (5.250,5);
\draw[->] (0,0) -- (7.28,0) node[below right]{$x$};
\draw[->] (0,0) -- (0,5.3) node[left]{$\psi$};
\draw[gray,dashed] (0,0.900) -- (7.00,0.900) node[right,black]{\scriptsize $\min\psi$};
\draw[gray,dashed] (0,4.040) -- (7.00,4.040) node[right,black,yshift=-3pt]{\scriptsize $\max\psi$};
\draw[gray,dotted] (0,4.150) -- (7.00,4.150) node[right,black,yshift=4pt]{\scriptsize $\tfrac76\min\psi$};
\draw[very thick,black] plot[smooth] coordinates {(0.000,3.171) (0.050,3.155) (0.100,3.139) (0.150,3.123) (0.200,3.107) (0.250,3.090) (0.300,3.074) (0.350,3.057) (0.400,3.040) (0.450,3.022) (0.500,3.005) (0.550,2.987) (0.600,2.969) (0.650,2.950) (0.700,2.932) (0.750,2.913) (0.800,2.894) (0.850,2.875) (0.900,2.856) (0.950,2.836) (1.000,2.816) (1.050,2.796) (1.100,2.776) (1.150,2.755) (1.200,2.735) (1.250,2.714) (1.300,2.692) (1.350,2.671) (1.400,2.649) (1.450,2.628) (1.500,2.605) (1.550,2.583) (1.600,2.561) (1.650,2.538) (1.700,2.515) (1.750,2.492) (1.800,2.468) (1.850,2.445) (1.900,2.421) (1.950,2.397) (2.000,2.373) (2.050,2.348) (2.100,2.323) (2.150,2.299) (2.200,2.273) (2.250,2.248) (2.300,2.222) (2.350,2.197) (2.400,2.170) (2.450,2.144) (2.500,2.118) (2.550,2.091) (2.600,2.065) (2.650,2.042) (2.700,2.025) (2.750,2.015) (2.800,2.014) (2.850,2.021) (2.900,2.037) (2.950,2.061) (3.000,2.090) (3.050,2.122) (3.100,2.155) (3.150,2.188) (3.200,2.220) (3.250,2.252) (3.300,2.284) (3.350,2.316) (3.400,2.348) (3.450,2.379) (3.500,2.410) (3.550,2.441) (3.600,2.472) (3.650,2.502) (3.700,2.533) (3.750,2.563) (3.800,2.593) (3.850,2.622) (3.900,2.652) (3.950,2.681) (4.000,2.710) (4.050,2.738) (4.100,2.767) (4.150,2.795) (4.200,2.823) (4.250,2.851) (4.300,2.879) (4.350,2.906) (4.400,2.933) (4.450,2.960) (4.500,2.987) (4.550,3.013) (4.600,3.040) (4.650,3.066) (4.700,3.091) (4.750,3.117) (4.800,3.142) (4.850,3.168) (4.900,3.193) (4.950,3.217) (5.000,3.242) (5.050,3.266) (5.100,3.290) (5.150,3.314) (5.200,3.338) (5.250,3.361) (5.300,3.384) (5.350,3.407) (5.400,3.430) (5.450,3.452) (5.500,3.475) (5.550,3.497) (5.600,3.519) (5.650,3.540) (5.700,3.562) (5.750,3.583) (5.800,3.604) (5.850,3.624) (5.900,3.645) (5.950,3.665) (6.000,3.685) (6.050,3.705) (6.100,3.725) (6.150,3.744) (6.200,3.763) (6.250,3.782) (6.300,3.801) (6.350,3.819) (6.400,3.838) (6.450,3.856) (6.500,3.874) (6.550,3.891) (6.600,3.909) (6.650,3.926) (6.700,3.943) (6.750,3.960) (6.800,3.976) (6.850,3.992) (6.900,4.009) (6.950,4.024) (7.000,4.040)};
\draw[very thick,blue!70!black,densely dashed] plot[smooth] coordinates {(0.000,3.171) (0.050,3.155) (0.100,3.139) (0.150,3.123) (0.200,3.107) (0.250,3.090) (0.300,3.074) (0.350,3.057) (0.400,3.040) (0.450,3.022) (0.500,3.005) (0.550,2.987) (0.600,2.969) (0.650,2.950) (0.700,2.932) (0.750,2.913) (0.800,2.894) (0.850,2.875) (0.900,2.856) (0.950,2.836) (1.000,2.816) (1.050,2.796) (1.100,2.776) (1.150,2.755) (1.200,2.735) (1.250,2.714) (1.300,2.692) (1.350,2.671) (1.400,2.649) (1.450,2.628) (1.500,2.605) (1.550,2.583) (1.600,2.561) (1.650,2.538) (1.700,2.515) (1.750,2.492) (1.800,2.468) (1.850,2.445) (1.900,2.421) (1.950,2.397) (2.000,2.373) (2.050,2.348) (2.100,2.323) (2.150,2.299) (2.200,2.273) (2.250,2.248) (2.300,2.222) (2.350,2.197) (2.400,2.170) (2.450,2.144) (2.500,2.118) (2.550,2.091) (2.600,2.064) (2.650,2.037) (2.700,2.009) (2.750,1.982) (2.800,1.954) (2.850,1.926) (2.900,1.898) (2.950,1.869) (3.000,1.841) (3.050,1.812) (3.100,1.782) (3.150,1.753) (3.200,1.723) (3.250,1.694) (3.300,1.664) (3.350,1.633) (3.400,1.603) (3.450,1.572) (3.500,1.541) (3.550,1.510) (3.600,1.479) (3.650,1.447) (3.700,1.415) (3.750,1.383) (3.800,1.351) (3.850,1.319) (3.900,1.286) (3.950,1.253) (4.000,1.220) (4.050,1.186) (4.100,1.153) (4.150,1.119) (4.200,1.085) (4.250,1.051) (4.300,1.016) (4.350,0.982) (4.400,0.952) (4.450,0.927) (4.500,0.909) (4.550,0.900) (4.600,0.900) (4.650,0.908) (4.700,0.924) (4.750,0.945) (4.800,0.970) (4.850,0.995) (4.900,1.020) (4.950,1.044) (5.000,1.069) (5.050,1.093) (5.100,1.117) (5.150,1.141) (5.200,1.165) (5.250,1.188) (5.300,1.211) (5.350,1.234) (5.400,1.257) (5.450,1.279) (5.500,1.302) (5.550,1.324) (5.600,1.346) (5.650,1.367) (5.700,1.389) (5.750,1.410) (5.800,1.431) (5.850,1.452) (5.900,1.472) (5.950,1.492) (6.000,1.512) (6.050,1.532) (6.100,1.552) (6.150,1.571) (6.200,1.590) (6.250,1.609) (6.300,1.628) (6.350,1.647) (6.400,1.665) (6.450,1.683) (6.500,1.701) (6.550,1.718) (6.600,1.736) (6.650,1.753) (6.700,1.770) (6.750,1.787) (6.800,1.803) (6.850,1.820) (6.900,1.836) (6.950,1.852) (7.000,1.867)};
\fill[black] (0.525,3.005) circle (1.8pt);
\draw[black,dotted] (0.525,0) -- (0.525,3.005);
\fill[black] (5.670,3.540) circle (1.8pt);
\draw[black,dotted] (5.670,0) -- (5.670,3.540);
\fill[blue!70!black] (1.575,2.561) circle (1.8pt);
\draw[blue!70!black,dotted] (1.575,0) -- (1.575,2.561);
\fill[blue!70!black] (6.475,1.701) circle (1.8pt);
\draw[blue!70!black,dotted] (6.475,0) -- (6.475,1.701);
\node[below] at (0,0) {\scriptsize $0$};
\node[below] at (7.00,0) {\scriptsize $L$};
\node[below] at (0.645,-0.02) {\scriptsize $\alpha(t_1)$};
\node[below,blue!70!black] at (1.575,-0.02) {\scriptsize $\alpha(t_2)$};
\node[below] at (5.570,-0.02) {\scriptsize $\beta(t_1)$};
\node[below,blue!70!black] at (6.455,-0.02) {\scriptsize $\beta(t_2)$};
\node at (2.800,0.3) {\scriptsize $\omega(t_1)$};
\node[blue!70!black] at (4.550,0.3) {\scriptsize $\omega(t_2)$};
\node[align=center] at (1.25,3.62) {\scriptsize $\psi_x\le-1,\ \psi_t=0$};
\node at (6.3,3.35) {\scriptsize $t=t_1$};
\node[blue!70!black,right] at (7.0,1.95) {\scriptsize $t=t_2$};
\node at (3.50,-0.9) {\small (a) the profiles $\psi(\cdot,t_1)$ and $\psi(\cdot,t_2)$, $t_1<t_2$};
\end{scope}
\begin{scope}[xshift=9.6cm]
\draw[->] (0,0) -- (4.4,0) node[below right]{$t$};
\draw[->] (0,0) -- (0,5.3);
\draw[thick,red!70!black] plot[smooth] coordinates {(0.080,0.000) (0.120,0.000) (0.160,0.006) (0.200,0.025) (0.240,0.068) (0.280,0.139) (0.320,0.237) (0.360,0.358) (0.400,0.497) (0.440,0.651) (0.480,0.814) (0.520,0.983) (0.560,1.154) (0.600,1.326) (0.640,1.496) (0.680,1.664) (0.720,1.827) (0.760,1.985) (0.800,2.138) (0.840,2.286) (0.880,2.427) (0.920,2.563) (0.960,2.692) (1.000,2.815) (1.040,2.932) (1.080,3.044) (1.120,3.149) (1.160,3.248) (1.200,3.342) (1.240,3.430) (1.280,3.513) (1.320,3.590) (1.360,3.663) (1.400,3.730) (1.440,3.792) (1.480,3.850) (1.520,3.903) (1.560,3.951) (1.600,3.995) (1.640,4.035) (1.680,4.070) (1.720,4.100) (1.760,4.127) (1.800,4.149) (1.840,4.168) (1.880,4.182) (1.920,4.192) (1.960,4.198) (2.000,4.200) (2.040,4.198) (2.080,4.192) (2.120,4.182) (2.160,4.168) (2.200,4.149) (2.240,4.127) (2.280,4.100) (2.320,4.070) (2.360,4.035) (2.400,3.995) (2.440,3.951) (2.480,3.903) (2.520,3.850) (2.560,3.792) (2.600,3.730) (2.640,3.663) (2.680,3.590) (2.720,3.513) (2.760,3.430) (2.800,3.342) (2.840,3.248) (2.880,3.149) (2.920,3.044) (2.960,2.932) (3.000,2.815) (3.040,2.692) (3.080,2.563) (3.120,2.427) (3.160,2.286) (3.200,2.138) (3.240,1.985) (3.280,1.827) (3.320,1.664) (3.360,1.496) (3.400,1.326) (3.440,1.154) (3.480,0.983) (3.520,0.814) (3.560,0.651) (3.600,0.497) (3.640,0.358) (3.680,0.237) (3.720,0.139) (3.760,0.068) (3.800,0.025) (3.840,0.006) (3.880,0.000) (3.920,0.000)};
\draw[thick,blue!70!black,dashed] plot[smooth] coordinates {(0.080,0.000) (0.120,0.000) (0.160,0.000) (0.200,0.003) (0.240,0.012) (0.280,0.030) (0.320,0.061) (0.360,0.106) (0.400,0.164) (0.440,0.234) (0.480,0.316) (0.520,0.406) (0.560,0.503) (0.600,0.605) (0.640,0.711) (0.680,0.819) (0.720,0.928) (0.760,1.037) (0.800,1.145) (0.840,1.251) (0.880,1.355) (0.920,1.457) (0.960,1.556) (1.000,1.652) (1.040,1.744) (1.080,1.832) (1.120,1.917) (1.160,1.998) (1.200,2.076) (1.240,2.149) (1.280,2.219) (1.320,2.284) (1.360,2.346) (1.400,2.403) (1.440,2.457) (1.480,2.507) (1.520,2.553) (1.560,2.595) (1.600,2.634) (1.640,2.668) (1.680,2.699) (1.720,2.727) (1.760,2.750) (1.800,2.770) (1.840,2.786) (1.880,2.799) (1.920,2.808) (1.960,2.814) (2.000,2.815) (2.040,2.814) (2.080,2.808) (2.120,2.799) (2.160,2.786) (2.200,2.770) (2.240,2.750) (2.280,2.727) (2.320,2.699) (2.360,2.668) (2.400,2.634) (2.440,2.595) (2.480,2.553) (2.520,2.507) (2.560,2.457) (2.600,2.403) (2.640,2.346) (2.680,2.284) (2.720,2.219) (2.760,2.149) (2.800,2.076) (2.840,1.998) (2.880,1.917) (2.920,1.832) (2.960,1.744) (3.000,1.652) (3.040,1.556) (3.080,1.457) (3.120,1.355) (3.160,1.251) (3.200,1.145) (3.240,1.037) (3.280,0.928) (3.320,0.819) (3.360,0.711) (3.400,0.605) (3.440,0.503) (3.480,0.406) (3.520,0.316) (3.560,0.234) (3.600,0.164) (3.640,0.106) (3.680,0.061) (3.720,0.030) (3.760,0.012) (3.800,0.003) (3.840,0.000) (3.880,0.000) (3.920,0.000)};
\node[below] at (0,0) {\scriptsize $0$};
\node[below] at (4,0) {\scriptsize $T$};
\node[red!70!black] at (2,4.75) {\scriptsize (i)};
\node[blue!70!black] at (2,2.2) {\scriptsize (ii)};
\node at (2,-0.9) {\small (b) the factor $e^{-2s\varphi}$};
\end{scope}
\end{tikzpicture}%
}
\caption{{\footnotesize Schematic of the weight $\varphi=\psi(x,t)/(t(T-t))$ (vertical axis truncated). (a) The well of $\psi(\cdot,t)$ follows $\omega(t)$: the left branch does not depend on $t$, by \eqref{psi4}, and the right branch is translated vertically. (b) $e^{-2s\varphi}$ lies between (i) $e^{-2s\min\psi/(t(T-t))}$ and (ii) $e^{-2s\max\psi/(t(T-t))}$, and vanishes at infinite order at $t=0$ and $t=T$.}}
\label{fig:weight}
\end{figure}
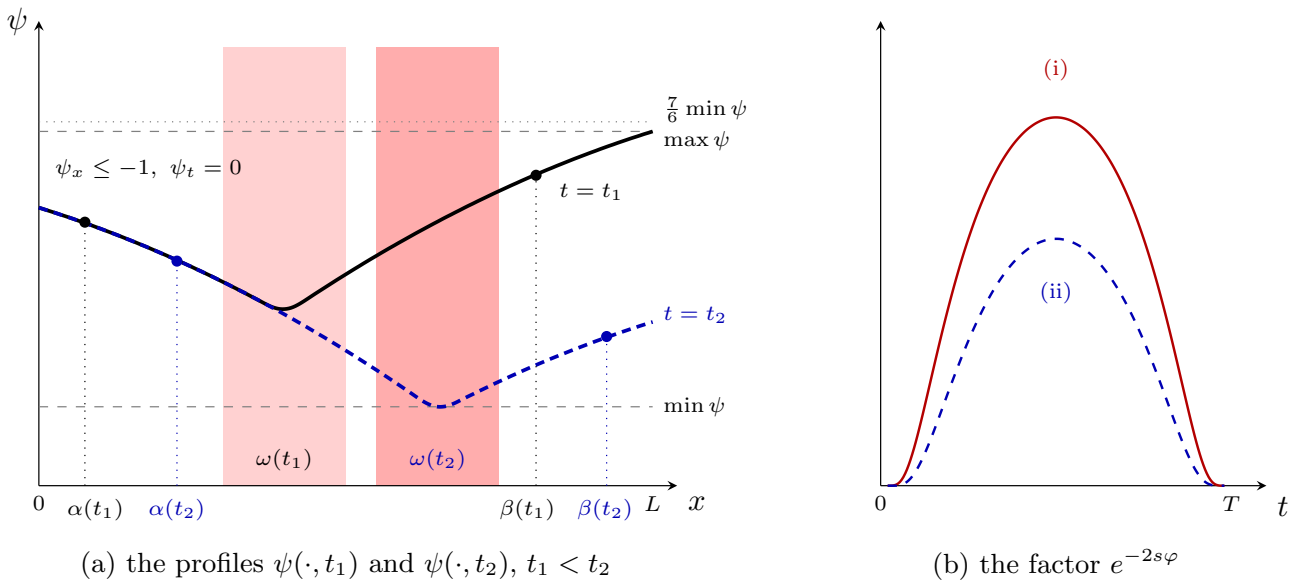

{By (H2$'$), $\alpha(t)\in[0,l_1(t)]$ and $\beta(t)\in[l_2(t),L]$ for every $t$, so that \eqref{psi2} and \eqref{psi4} give
\begin{equation}\label{psi_bdry}
\psi_x(\alpha(t),t)\le-1,\qquad \psi_x(\beta(t),t)\ge1,\qquad \psi_t(\alpha(t),t)=0\qquad\forall t\in[0,T].
\end{equation}}
The weight is illustrated in Figure \ref{fig:weight} {(at two different times)}.

In contrast with \cite[(3.3)--(3.7)]{capistrano2015internal}, only \eqref{psi2}--\eqref{psi_bounds} are needed.

We set
\begin{equation}\label{weight}
\theta(t):=\frac{1}{t(T-t)},\qquad \vf(x,t):=\psi(x,t)\,\theta(t),\qquad (x,t)\in[0,L]\times(0,T).
\end{equation}
Since $\theta'=(2t-T)\theta^2$, $\theta''=2\theta^2+2(2t-T)^2\theta^3$ and $\theta\ge 4/T^2$, {we have $\theta\le\frac{T^2}{4}\theta^2\le\frac{T^4}{16}\theta^3$, $|\theta'|\le T\theta^2$ and $|\theta''|\le\frac52T^2\theta^3$; together with \eqref{psi_bounds} and the identities
\[
\partial_t\partial_x^j\vf=\partial_t\partial_x^j\psi\,\theta+\partial_x^j\psi\,\theta',\qquad
\partial_t^2\partial_x^j\vf=\partial_t^2\partial_x^j\psi\,\theta+2\,\partial_t\partial_x^j\psi\,\theta'+\partial_x^j\psi\,\theta'',
\]
this gives a constant $C=C(\psi,T)$} such that for $j\le 6$, $(x,t)\in[0,L]\times(0,T)$,
\begin{equation}\label{weight_bounds}
|\partial_x^j\vf|\le C\theta,\qquad |\partial_t\partial_x^j\vf|\le CT\theta^2,\qquad |\partial_t^2\partial_x^j\vf|\le CT^2\theta^3 .
\end{equation}
{When $\psi$ does not depend on $t$ (fixed $\omega$), $C$ depends only on $\psi$.}

\subsection{Statement}\label{subsec_statement}
Let $\W$ be the space of functions $q$ such that $q\sh\in L^2(0,T';H^3(0,1))\cap H^1(0,T';L^2(0,1))$ and $q\sh(0,\sigma)=q\sh(1,\sigma)=q\sh_y(1,\sigma)=0$, with the natural norm, and let $\Cc$ be the subspace of those $q$ with $q\sh\in C^\infty([0,1]\times[0,T'])$. To see that $\Cc$ is dense in $\W$, first mollify $q\sh$ in time after reflection. This gives smooth maps of time into $\mathcal D$. Then approximate these maps and their time derivatives by finite-dimensional projections onto smooth functions dense in $\mathcal D$ for the $H^3$ norm. Such a dense set is obtained by smooth approximation in $H^3$ and correction of the three boundary traces by polynomials. This gives convergence in both norms defining $\W$. By (H1) and \eqref{chain}, every $q\in\Cc$ has continuous derivatives $q_t,q_x,q_{xx},q_{xxx},q_{xt}$ up to the boundary of $Q_T$.

\begin{theorem}\label{thm_carleman}
Assume (H1), {(H2$'$)}, \eqref{normalization}, and let $\psi$ be as in Lemma \ref{lem_psi}. There exist $C>0$ and $s_0>0$, depending on $T$, $\psi$ {(that is, on $L$, $\eta_0$, $\|l_i'\|_{L^\infty(0,T)}$ and $\|l_i''\|_{L^\infty(0,T)}$, $i=1,2$, through \eqref{psi_bounds})} and $\|\alpha'\|_{L^\infty(0,T)}$ (and nondecreasing with respect to $\|\alpha'\|_{L^\infty(0,T)}$), such that:
\begin{enumerate}
\item[(i)] for all $s\ge s_0$ and all $q\in\W$,
\begin{equation}\label{carleman}
\begin{gathered}
\ii [s\vf |q_{xx}|^2 +(s\vf )^3 |q_x|^2 +(s\vf )^5 |q|^2 ]e^{-2s\vf} \,dx dt\\
+\int_0^T  \Big( \big[ (s\vf  |q_{xx}|^2 +(s\vf)^3 |q_{x}|^2)e^{-2s\vf }\big]_{x=\alpha(t)} +  \big[s\vf  |q_{xx}|^2 e^{-2s\vf } \big]_{x=\beta(t)} \Big)dt  \\
\le
C\Big( \ii |q_t+q_{xxx}|^2 e^{-2s\vf} \,dxdt\\
+ {\iiot} [s\vf |q_{xx}|^2 +(s\vf )^3 |q_x|^2 +(s\vf )^5 |q|^2 ]e^{-2s\vf}\, dx dt \Big);
\end{gathered}
\end{equation}
\item[(ii)] for all $s\ge s_0$, $q_0\in L^2(D_0)$ and $F\in L^2(Q_T)$, the solution $q$ of \eqref{airy} satisfies
\begin{equation}\label{carleman2}
\begin{gathered}
\ii [s\vf |q_{xx}|^2 +(s\vf )^3 |q_x|^2 +(s\vf )^5 |q|^2 ]e^{-2s\vf} \,dx dt\\
\le
C \ii |F|^2 e^{-2s\vf} \,dxdt\\
+ C{\iiot} [s\vf |q_{xx}|^2 +(s\vf )^3 |q_x|^2 +(s\vf )^5 |q|^2 ]e^{-2s\vf}\, dx dt .
\end{gathered}
\end{equation}
\end{enumerate}
\end{theorem}

For continuous observation endpoints satisfying (H2), choose the weight
using the smooth subinterval of Lemma \ref{lem_regul}. The resulting
inequalities hold with the local integrals over the original
$\omega(t)$ as well, since they have nonnegative integrands.

\subsection{The conjugated operator and an exact identity}\label{subsec_identity}
Let $q\in\Cc$ and $s>0$, and set
\[
u:=e^{-s\vf}q,\qquad w:=e^{-s\vf}(\partial_t+\partial_x^3)(e^{s\vf}u).
\]
A direct computation gives
\begin{equation}\label{conj}
\begin{aligned}
w=Mu:={}&u_t+u_{xxx}+3s\vf_xu_{xx}+(3s^2\vf_x^2+3s\vf_{xx})u_x\\
&+\big(s^3\vf_x^3+3s^2\vf_x\vf_{xx}+s(\vf_t+\vf_{xxx})\big)u .
\end{aligned}
\end{equation}
We split $M=M_1+M_2$ into its formally self-adjoint and skew-adjoint parts:
\begin{equation}\label{M1M2}
\begin{gathered}
M_1u:=3s(\vf_xu_x)_x+\gamma u,\qquad M_2u:=u_t+u_{xxx}+3s^2(\vf_x^2u_x+\vf_x\vf_{xx}u),\\
\gamma:=s(\vf_t+\vf_{xxx})+s^3\vf_x^3 .
\end{gathered}
\end{equation}
Then, with $(f,g):=\ii fg\,dxdt$ and $\|f\|^2=(f,f)$,
\begin{equation}\label{split}
\|w\|^2=\|M_1u\|^2+\|M_2u\|^2+2(M_1u,M_2u)\ \ge\ 2(M_1u,M_2u).
\end{equation}
The function $u$ satisfies
\begin{equation}\label{bc_u}
u=0\ \text{on }\Sigma_\alpha\cup\Sigma_\beta,\qquad u_x=0\ \text{on }\Sigma_\beta,\qquad u_t(\alpha(t),t)=-\alpha'(t)u_x(\alpha(t),t),
\end{equation}
the last identity being obtained by differentiating $u(\alpha(t),t)=0$ with respect to $t$. Moreover, since $q\sh$ is smooth and $e^{-s\vf}\theta^k\to0$ as $t\to0^+$ or $t\to T^-$ for all $k$, $u$ and its derivatives up to order three in $x$ and the mixed derivatives $u_t,u_{xt}$ tend to $0$ uniformly as $t\to0^+$ or $t\to T^-$.

\begin{lemma}\label{lem_identity}
For $q\in\Cc$ and $u=e^{-s\vf}q$ we have
\begin{equation}\label{identity}
\begin{aligned}
2(M_1u,M_2u)={}&\ii P\,u^2\,dxdt+\ii R\,u_x^2\,dxdt\\
&-9s\ii\vf_{xx}u_{xx}^2\,dxdt+\int_0^T\mathcal B(t)\,dt,
\end{aligned}
\end{equation}
where
\[
\begin{aligned}
P&:=-(\gamma_t+\gamma_{xxx}+3s^2\vf_x^2\gamma_x)+9s^3\big((\vf_x^2\vf_{xx})_{xx}-(\vf_x\vf_{xx}^2)_x\big),\\
R&:=-18s^3\vf_x^2\vf_{xx}+6s(\vf_{xt}+\vf_{xxxx}),\\
\mathcal B(t)&:=\big[3s\vf_xu_{xx}^2\big]_{x=\beta(t)}-\big[3s\vf_xu_{xx}^2+6s\vf_{xx}u_xu_{xx}\big]_{x=\alpha(t)}\\
&\qquad+\Big[\big(-8s^3\vf_x^3+s(\vf_t+4\vf_{xxx})+3s\,\alpha'(t)\,\vf_x\big)u_x^2\Big]_{x=\alpha(t)} .
\end{aligned}
\]
\end{lemma}

The last term in $\mathcal B(t)$, namely $3s\,\alpha'(t)\,\vf_x\,u_x^2$ at $x=\alpha(t)$, is the only difference with respect to the cylindrical case $\alpha\equiv0$, $\beta\equiv L$ (compare with \cite[(3.20)--(3.22)]{capistrano2015internal}, up to a misprint in the coefficient of $\vf_{xx}u_xu_{xx}$ in \cite[(3.22) and Claim 3.6]{capistrano2015internal}, which should be $6s$; this does not affect the argument). We have also checked \eqref{identity} by an exact symbolic computation, with polynomial $\alpha$, $\beta$, $\psi(x,t)$ and $u$ satisfying \eqref{bc_u}.

\begin{proof}
We write $2(M_1u,M_2u)=I_1+I_2$, with $I_1:=2(\gamma u,M_2u)$ and $I_2:=2(3s(\vf_xu_x)_x,M_2u)$. The integrations by parts in $x$ are performed at fixed $t$ on $D_t$, using \eqref{bc_u}, and those in $t$ by \eqref{reynolds}; the terms at $t=0$ and $t=T$ vanish.

\smallskip\noindent\emph{The term $I_1$.} Since $u^2=0$ on $\Sigma_\alpha\cup\Sigma_\beta$, \eqref{reynolds} gives $2\ii\gamma uu_t=-\ii\gamma_tu^2$, and the usual integrations by parts in $x$ give
\begin{equation}\label{I1}
I_1=-\ii(\gamma_t+\gamma_{xxx}+3s^2\vf_x^2\gamma_x)u^2+3\ii\gamma_xu_x^2+\int_0^T\gamma(\alpha(t),t)u_x^2(\alpha(t),t)\,dt .
\end{equation}

\smallskip\noindent\emph{The term of $I_2$ containing $u_t$ (the new term).} Integrating by parts in $x$,
\[
2\int_{D_t}(\vf_xu_x)_xu_t\,dx=2\big[\vf_xu_xu_t\big]_{\alpha(t)}^{\beta(t)}-\int_{D_t}\vf_x(u_x^2)_t\,dx .
\]
By \eqref{bc_u}, the boundary term equals $2\alpha'(t)\vf_x(\alpha(t),t)u_x^2(\alpha(t),t)$. Applying \eqref{reynolds} to $G=\vf_xu_x^2$, which vanishes on $\Sigma_\beta$,
\[
\ii\vf_x(u_x^2)_t=\int_0^T\alpha'(t)\vf_x(\alpha(t),t)u_x^2(\alpha(t),t)\,dt-\ii\vf_{xt}u_x^2 .
\]
Therefore
\begin{equation}\label{newterm}
2\ii(\vf_xu_x)_xu_t\,dxdt=\ii\vf_{xt}u_x^2\,dxdt+\int_0^T\alpha'(t)\,\vf_x(\alpha(t),t)\,u_x^2(\alpha(t),t)\,dt .
\end{equation}

\smallskip\noindent\emph{The other terms of $I_2$.} By integrations by parts in $x$ only,
\[
\begin{aligned}
2\int_{D_t}(\vf_xu_x)_xu_{xxx}\,dx={}&-3\int_{D_t}\vf_{xx}u_{xx}^2+\int_{D_t}\vf_{xxxx}u_x^2\\&+\big[\vf_xu_{xx}^2+2\vf_{xx}u_xu_{xx}-\vf_{xxx}u_x^2\big]_{\alpha(t)}^{\beta(t)},\\
2\int_{D_t}(\vf_xu_x)_x(\vf_x^2u_x+\vf_x\vf_{xx}u)\,dx={}&-3\int_{D_t}\vf_x^2\vf_{xx}u_x^2+\big[\vf_x^3u_x^2\big]_{\alpha(t)}^{\beta(t)}\\&+\int_{D_t}\big((\vf_x^2\vf_{xx})_{xx}-(\vf_x\vf_{xx}^2)_x\big)u^2 .
\end{aligned}
\]
Multiplying \eqref{newterm} and these identities by $3s$, $3s$ and $9s^3$, adding the result to \eqref{I1}, and using $u_x(\beta(t),t)=0$, $3\gamma_x=3s(\vf_{xt}+\vf_{xxxx})+9s^3\vf_x^2\vf_{xx}$ and $\gamma+3s\vf_{xxx}-9s^3\vf_x^3=-8s^3\vf_x^3+s(\vf_t+4\vf_{xxx})$, we obtain \eqref{identity}.
\end{proof}

\subsection{Proof of Theorem \ref{thm_carleman}}\label{subsec_proof}
Throughout the proof, $C$ denotes various positive constants depending only on $T$ and $\psi$ {(through \eqref{weight_bounds})}, and we assume $s\ge1$. {Set $\omega^c(t):=[0,L]\setminus\omega(t)$; by \eqref{psi2}, $-\psi_{xx}=1$ and $|\psi_x|\ge1$ on $\omega^c(t)$ for every $t$.}

\smallskip\noindent Steps 1--4 below correspond to \cite[Claims 3.3--3.6]{capistrano2015internal}; only Step 4 is affected by the motion of the boundary{, and the motion of the control region enters only through the constant in \eqref{weight_bounds}}.

\smallskip\noindent\emph{Step 1: the zero order terms.} By \eqref{weight_bounds}, the term of highest order in $s$ in $P$ is
\[
-3s^2\vf_x^2\cdot 3s^3\vf_x^2\vf_{xx}=-9s^5\vf_x^4\vf_{xx}=9s^5\theta^5(\psi_x)^4(-\psi_{xx}),
\]
while
\[
|P+9s^5\vf_x^4\vf_{xx}|\le C(s^3\theta^4+s\theta^3)\le Cs^{-2}(s\theta)^5 .
\]
Hence there is $s_1=s_1(T,\psi)$ such that for $s\ge s_1$,
\begin{equation}\label{claim1}
\ii Pu^2\ge c\ii(s\theta)^5u^2-C{\iiot}(s\theta)^5u^2 .
\end{equation}

\noindent\emph{Step 2: the first order terms.} We have
\[
\begin{gathered}
-18s^3\vf_x^2\vf_{xx}=18(s\theta)^3(\psi_x)^2(-\psi_{xx})\ge18(s\theta)^3\quad\text{on }\omega^c(t),\\
|18s^3\vf_x^2\vf_{xx}|\le C(s\theta)^3\ \ \text{on }\omega(t),\qquad |6s(\vf_{xt}+\vf_{xxxx})|\le Cs\theta^2\le Cs^{-2}(s\theta)^3.
\end{gathered}
\]
Thus, for $s\ge s_2(T,\psi)$,
\begin{equation}\label{claim2}
\ii Ru_x^2\ge c\ii(s\theta)^3u_x^2-C{\iiot}(s\theta)^3u_x^2 .
\end{equation}

\noindent\emph{Step 3: the second order terms.} Since $-\psi_{xx}=1$ on $\omega^c(t)$,
\begin{equation}\label{claim3}
-9s\ii\vf_{xx}u_{xx}^2\ge c\ii s\theta u_{xx}^2-C{\iiot} s\theta u_{xx}^2 .
\end{equation}

\noindent\emph{Step 4: the boundary terms.} By \eqref{psi_bdry}, $\vf_x(\beta(t),t)\ge\theta$ and $\vf_x(\alpha(t),t)\le-\theta${, and $\vf_t(\alpha(t),t)=\psi(\alpha(t),t)\theta'(t)$}. Hence
\[
\begin{gathered}
\big[3s\vf_xu_{xx}^2\big]_{x=\beta(t)}\ge3s\theta\,u_{xx}^2(\beta(t),t),\qquad -\big[3s\vf_xu_{xx}^2\big]_{x=\alpha(t)}\ge3s\theta\,u_{xx}^2(\alpha(t),t),\\
\big|6s\vf_{xx}u_xu_{xx}\big|_{x=\alpha(t)}\le\frac32s\theta u_{xx}^2(\alpha(t),t)+Cs\theta u_x^2(\alpha(t),t),
\end{gathered}
\]
and, since $-8s^3\vf_x^3\ge8(s\theta)^3$ at $x=\alpha(t)$,
\[
-8s^3\vf_x^3+s(\vf_t+4\vf_{xxx})+3s\alpha'\vf_x\ \ge\ 8(s\theta)^3-C\big(s\theta^2+(1+\|\alpha'\|_\infty)s\theta\big)\quad\text{at }x=\alpha(t).
\]
Since $s\theta^2\le\frac{T^2}{4s^2}(s\theta)^3$ and $s\theta\le\frac{T^4}{16s^2}(s\theta)^3$, there is $s_3$, depending on $T,\psi$ and (nondecreasingly) on $\|\alpha'\|_{L^\infty(0,T)}$, such that for $s\ge s_3$
\begin{equation}\label{claim4}
\int_0^T\mathcal B(t)\,dt\ge c\int_0^T\Big(s\theta u_{xx}^2(\alpha(t),t)+s\theta u_{xx}^2(\beta(t),t)+(s\theta)^3u_x^2(\alpha(t),t)\Big)dt .
\end{equation}
One can take $s_3=C(T,\psi)(1+\|\alpha'\|_{L^\infty(0,T)})^{1/2}$. This is the only place where the motion of the boundary plays a role.

\smallskip\noindent\emph{Step 5: conclusion for $q\in\Cc$.} Combining \eqref{split}, \eqref{identity} and \eqref{claim1}--\eqref{claim4}, we infer that for $s\ge s_0:=\max(1,s_1,s_2,s_3)$,
\begin{equation}\label{C40}
\begin{gathered}
\ii[(s\theta)^5u^2+(s\theta)^3u_x^2+s\theta u_{xx}^2]\\
+\int_0^T\big[s\theta u_{xx}^2(\alpha(t),t)+s\theta u_{xx}^2(\beta(t),t)+(s\theta)^3u_x^2(\alpha(t),t)\big]dt\\
\le C\Big(\ii|w|^2+{\iiot}[(s\theta)^5u^2+(s\theta)^3u_x^2+s\theta u_{xx}^2]\Big).
\end{gathered}
\end{equation}
Now $q=e^{s\vf}u$, so that
\[
\begin{gathered}
e^{-s\vf}q_x=u_x+s\vf_xu,\qquad e^{-s\vf}q_{xx}=u_{xx}+2s\vf_xu_x+(s\vf_{xx}+s^2\vf_x^2)u,\\
u_x=e^{-s\vf}(q_x-s\vf_xq),\qquad u_{xx}=e^{-s\vf}\big(q_{xx}-2s\vf_xq_x+(s^2\vf_x^2-s\vf_{xx})q\big).
\end{gathered}
\]
Since $\min\psi\,\theta\le\vf\le\max\psi\,\theta$, these relations show that the left-hand side (resp. the integral over $\omega(t)$) of \eqref{C40} is bounded from below (resp. from above) by a constant times the corresponding quantity in \eqref{carleman}; at $x=\alpha(t)$ we use $q=0$, which gives $u_x=e^{-s\vf}q_x$ and $u_{xx}=e^{-s\vf}(q_{xx}-2s\vf_xq_x)$, and at $x=\beta(t)$ we use $q=q_x=0$, which gives $u_{xx}=e^{-s\vf}q_{xx}$. Since $w=e^{-s\vf}(q_t+q_{xxx})$, \eqref{carleman} follows for $q\in\Cc$.

\smallskip\noindent\emph{Step 6: extension to $\W$.} The weights $e^{-2s\vf}\vf^k$ are bounded on $Q_T$ for all $k\ge0$; therefore, by \eqref{chain}--\eqref{equivL2} and the continuity of the traces $H^3(0,1)\to\R$ of $g,g',g''$, all the terms in \eqref{carleman} are continuous for the norm of $\W$. By density, \eqref{carleman} holds for all $q\in\W$.

\smallskip\noindent\emph{Step 7: proof of (ii).} Pick $q_0^n$ with $q_0^n(\alpha(0)+\ell(0)\,\cdot\,)\in\mathcal D$ and $F^n$ with $(F^n)\sh\in C^1([0,T'];L^2(0,1))$ such that $q_0^n\to q_0$ in $L^2(D_0)$ and $F^n\to F$ in $L^2(Q_T)$, and let $q^n$ denote the corresponding solutions. By Lemma \ref{lem_reg}(ii), $q^n\in\W$, so that \eqref{carleman} (and a fortiori \eqref{carleman2}) holds for $q^n$. Let $\rho(t):=\theta(t)^{5/2}e^{-s\min\psi\,\theta(t)}$, which is a $C^1$ function on $[0,T]$ vanishing at $t=0$ and $t=T$. Then $p^n:=\rho q^n$ solves \eqref{airy_zero} with $F$ replaced by $\rho F^n+\rho'q^n$, and by Lemmas \ref{lem_energy}(i) and \ref{lem_reg}(i), $\rho(q^n-q)\to0$ in $L^2(0,T;H^2(D_t))$. Since $e^{-2s\vf}(s\vf)^k\le C_s\,\rho^2$ for $k\le5$, all the terms in \eqref{carleman2} for $q^n$ converge to the corresponding terms for $q$, and \eqref{carleman2} follows.\qed

\subsection{The adjoint system with a potential}\label{subsec_adj}
For the adjoint system \eqref{adjoint} (whose Neumann condition is at the left endpoint) we use the reflection $(x,t)\mapsto(L-x,T-t)$. Set
\[
\begin{gathered}
\hat\alpha(t):=L-\beta(T-t),\qquad \hat\beta(t):=L-\alpha(T-t),\\
{\hat\omega(t):=\big(L-l_2(T-t),\,L-l_1(T-t)\big)}.
\end{gathered}
\]
Then $(\hat\alpha,\hat\beta,\hat\omega)$ satisfies (H1), {(H2$'$)} and \eqref{normalization}, with $\|\hat\alpha'\|_\infty=\|\beta'\|_\infty$ {and the same $\eta_0$}. Let $\hat\psi$ be given by Lemma \ref{lem_psi} for $(\hat\alpha,\hat\beta,\hat\omega)$, and set
\begin{equation}\label{tildeweight}
\begin{gathered}
\tilde\psi(x,t):=\hat\psi(L-x,T-t),\qquad \tilde\vf(x,t):=\tilde\psi(x,t)\theta(t),\\
\vfh(t):=\theta(t)\max_{[0,L]\times[0,T]}\tilde\psi,\qquad \vfc(t):=\theta(t)\min_{[0,L]\times[0,T]}\tilde\psi .
\end{gathered}
\end{equation}
Note that $\theta(T-t)=\theta(t)$ and, by \eqref{psi3},
\begin{equation}\label{43}
\vfc\le\tilde\vf\le\vfh<\frac76\vfc\qquad\text{in }Q_T .
\end{equation}

\begin{corollary}\label{cor_carleman}
Let $\xi\in\Pot\cap L^\infty(Q_T)$. There exist $\tilde s_0$ and $C$, depending on $T$, $L$, $\ell_0$, $\tilde\psi$ {(through \eqref{psi_bounds} for the reflected data)}, $\|\beta'\|_{L^\infty(0,T)}$ and $\|\xi\|_{L^\infty(0,T;L^2(D_t))}$ (in a nondecreasing way with respect to the last two quantities), such that for all $s\ge\tilde s_0$ and all $v_T\in L^2(D_T)$ the solution $v$ of \eqref{adjoint} satisfies
\begin{equation}\label{carleman_adj}
\begin{gathered}
\ii[s\tilde\vf|v_{xx}|^2+(s\tilde\vf)^3|v_x|^2+(s\tilde\vf)^5|v|^2]e^{-2s\tilde\vf}dxdt\\
\le C{\iiot}[s\tilde\vf|v_{xx}|^2+(s\tilde\vf)^3|v_x|^2+(s\tilde\vf)^5|v|^2]e^{-2s\tilde\vf}dxdt .
\end{gathered}
\end{equation}
\end{corollary}

\begin{proof}
The function $q(x,t):=v(L-x,T-t)$ is defined on the reflected domain
\[
\hat Q_T:=\{(x,t):\ \hat\alpha(t)<x<\hat\beta(t),\ 0<t<T\}
\]
and solves $q_t+q_{xxx}=F:=-(1+\hat\xi)q_x\in L^2(\hat Q_T)$, where $\hat\xi(x,t):=\xi(L-x,T-t)$, with the boundary conditions of \eqref{airy} on $\hat Q_T$ and $q(\cdot,0)=v_T(L-\cdot)$. Let $\hat D_t:=(\hat\alpha(t),\hat\beta(t))$. We apply Theorem \ref{thm_carleman}(ii) in $\hat Q_T$ with the weight $\vf^{\rm r}:=\hat\psi\theta$. With $u=e^{-s\vf^{\rm r}}q$, by \eqref{sobolev} (and $u=0$ on the lateral boundary),
\[
\begin{aligned}
\int\!\!\!\int_{\hat Q_T}|F|^2e^{-2s\vf^{\rm r}}&\le2\int_0^T\big(|\hat D_t|+\|\hat\xi(t)\|^2_{L^2(\hat D_t)}\big)\|u_x+s\vf^{\rm r}_xu\|^2_{L^\infty(\hat D_t)}dt\\
&\le C\big(1+\|\xi\|^2_{L^\infty(0,T;L^2(D_t))}\big)\int\!\!\!\int_{\hat Q_T}\big[u_x^2+u_{xx}^2+s^2\theta^2(u^2+u_x^2)\big]dxdt .
\end{aligned}
\]
By the relations of Step 5 in the proof of Theorem \ref{thm_carleman}, the last integral (which is finite by Step 7) is bounded by $C(s\min_{(0,T)}\theta)^{-1}$ times the left-hand side of \eqref{carleman2} (written for $q$ in $\hat Q_T$). Since $s\theta\ge 4s/T^2$, this term is absorbed for $s\ge\tilde s_0$ large enough, depending on $\|\xi\|_{L^\infty(0,T;L^2(D_t))}$. Coming back to $q$ and then to $v$ (note that $\vf^{\rm r}(L-x,T-t)=\tilde\vf(x,t)$ and that {$x\in\hat\omega(t)$ if and only if $L-x\in\omega(T-t)$, so that the local term becomes an integral over $\{x\in\omega(t)\}$}), we get \eqref{carleman_adj} when $\xi\in\Y\cap L^\infty(Q_T)$. For general $\xi\in\Pot$, we use the consequence \eqref{NewCarl}, established below by approximation.
\end{proof}

\section{Observability and null controllability of the linearized system}\label{sec4}

We remove the local terms $v_x,v_{xx}$ of \eqref{carleman_adj} by the smoothing effect, which gives an $L^2$ observability inequality and, by duality, controls in $L^2(\mathcal O_T)$. {(H2$'$) is assumed, as explained after Lemma \ref{lem_regul}.}

\subsection{Removing the local derivative terms}

\begin{lemma}\label{lem_newcarleman}
Let $R>0$ and take $s_R\ge1$ as in Corollary \ref{cor_carleman} for the
physical bound $\|\xi\|_{L^\infty(0,T;L^2(D_t))}\le\sqrt L\,R$.
There is $C>0$, depending only on $T$, the geometry, the weight and $R$,
such that for all $\xi\in\Pot$ with $\|\xi\|_{\Pot}\le R$, all $s\ge s_R$
and all $v_T\in L^2(D_T)$, the solution of \eqref{adjoint} satisfies
\begin{equation}\label{NewCarl}
\begin{aligned}
\mathcal I_s(v)&:=\ii\big[(s\vfc)^5|v|^2+(s\vfc)^3|v_x|^2
       +s\vfc|v_{xx}|^2\big]e^{-2s\vfh}\,dxdt\\
&\le Cs^7\int_0^T e^{s(12\vfh-14\vfc)}\vfc^{37}
             \|v(t)\|_{L^2(\omega(t))}^2\,dt .
\end{aligned}
\end{equation}
\end{lemma}

\begin{proof}
First suppose $\xi\in L^\infty(Q_T)$ and use \eqref{carleman_adj}, which gives
\begin{equation}\label{L2new}
\mathcal I_s(v)\le C\sum_{j=0}^2 s^{5-2j}
 \int_0^T\vfc^{5-2j}e^{-2s\vfc}\|v(t)\|_{H^j(\omega(t))}^2\,dt .
\end{equation}
We use two smoothing steps of the type in \cite[Lemma 3.7]{capistrano2015internal}.
The regularity $H^{7/3}$ suffices for interpolation with the $L^2$ observation.
It is obtained using a source of Sobolev order $1/3$, below the threshold
for a Dirichlet trace in the interpolation of the Airy source spaces.
The product $\zeta\hat v_y$ can have a nonzero trace at $y=1$.

\smallskip\noindent\emph{Smoothing in the fixed variables.}
Set $\hat v=v\sh$ and
\[
\Theta_1=e^{-s\vfh}\vfc^{-1/2},\qquad
\Theta_2=e^{-s\vfh}\vfc^{-5/2},\qquad
\hat v_j(y,\sigma)=\Theta_j(t(\sigma))\hat v(y,\sigma)\quad (j=1,2).
\]
Both weighted states satisfy the backward Airy equation, with the boundary
conditions in \eqref{transf_adjoint} and zero final datum. Their sources are
\[
\begin{aligned}
\hat f_1&=\Theta_1\zeta\hat v_y-\partial_\sigma\Theta_1\,\hat v,\\
\hat f_2&=(\Theta_2/\Theta_1)\zeta(\hat v_1)_y
             -(\partial_\sigma\Theta_2/\Theta_1)\hat v_1.
\end{aligned}
\]
Since $\partial_\sigma=\ell^3\partial_t$, $\vfh$ and $\vfc$ are
constant multiples of $\theta$, and $\theta$ is bounded below,
\[
|\partial_\sigma\Theta_1|\le Cs\vfc^{3/2}e^{-s\vfh},\qquad
|\Theta_2/\Theta_1|+|\partial_\sigma\Theta_2/\Theta_1|\le Cs.
\]
Using $\|w\|_\infty^2\le C\|w\|_2\|w\|_{H^1}$ on $(0,1)$ with
$w=\hat v_y$, followed by Young's inequality, we obtain
\[
\begin{aligned}
\|\hat f_1\|_{L^2(Q')}^2
&\le C\ii\big[s^2\vfc^3|v|^2+s|v_x|^2+s^{-1}|v_{xx}|^2\big]
                  e^{-2s\vfh}\,dxdt\\
&\le Cs^{-2}\mathcal I_s(v).
\end{aligned}
\]
Here the first product estimate uses $\|\zeta\|_{L^\infty(L^2)}\le C(1+R)$,
and all weighted terms are finite by \eqref{carleman_adj}.
By \cite[Proposition 2.4]{capistrano2015internal},
$\|\hat v_1\|_{Y_{1/2}}\le C\|\hat f_1\|_{L^2(Q')}$.
In particular $(\hat v_1)_y\in L^4(0,T';H^{1/2}(0,1))$, and
$\zeta\in L^4(0,T';H^{1/2}(0,1))$ by interpolation in $Z(Q')$.
The Sobolev product estimate
$H^{1/2}\cdot H^{1/2}\subset H^{1/3}$ and H\"older's inequality in
time give
\[
\|\hat f_2\|_{L^2(0,T';H^{1/3}(0,1))}
\le Cs(1+R)\|\hat v_1\|_{Y_{1/2}}.
\]
Interpolating the Airy source estimates in
\cite[Propositions 2.3 and 2.4]{capistrano2015internal} with parameter
$1/6$ between $X_{1/2}$ and $X_1$ yields
\[
\|\hat v_2\|_{L^2(0,T';H^{7/3}(0,1))}
\le C\|\hat f_2\|_{L^2(0,T';H^{1/3}(0,1))}.
\]
Here $(L^2,H^2_0)_{[1/6]}=H^{1/3}$ on $(0,1)$ \cite[Proposition 2.8]{audiard2019}, and the corresponding
interpolation of the solution norms embeds into $L^2(H^{7/3})$.
By restriction to $\omega(t)$, \eqref{equivnorms} and the preceding
bounds,
\begin{equation}\label{o23}
\int_0^T e^{-2s\vfh}\vfc^{-5}
  \|v(t)\|_{H^{7/3}(\omega(t))}^2\,dt
\le C_3\mathcal I_s(v).
\end{equation}

\smallskip\noindent\emph{Local interpolation and absorption.}
For $j=1,2$, set $a_j=3j/7$. Interpolation between $L^2$ and $H^{7/3}$
on $\omega(t)$ gives $\|v\|_{H^j}\le C\|v\|_{H^{7/3}}^{a_j}
\|v\|_{L^2}^{1-a_j}$. The constant is uniform since
$\ell_\omega(t)$ is bounded above and bounded away from zero.
For each $j$, Young's inequality bounds the associated integrand in
\eqref{L2new} by $\eps e^{-2s\vfh}\vfc^{-5}\|v\|_{H^{7/3}}^2$
plus $C_\eps\|v\|_{L^2}^2$ times the weight
\[
s^{(5-2j)/(1-a_j)}\vfc^{(5-2j+5a_j)/(1-a_j)}
            e^{2s(a_j\vfh-\vfc)/(1-a_j)}.
\]
For $j=2$ this is $s^7\vfc^{37}e^{s(12\vfh-14\vfc)}$. It dominates,
up to a constant, the weights for $j=0,1$, since $s\ge1$, $\vfc$ is
bounded below and $\vfh\ge\vfc$. Using \eqref{o23}, choose $\eps$
small enough to absorb the $H^{7/3}$ contributions. This proves
\eqref{NewCarl} for bounded potentials.

\smallskip\noindent\emph{General potentials.}
Use Remark \ref{rem_potential} to approximate $\xi$ by smooth bounded
potentials $\xi_n$. The pulled-back $L^\infty(L^2)$ bound ensures
$\|\xi_n\|_{L^\infty(L^2(D_t))}\le\sqrt{L}R$, so the threshold $s_R$
works for every $n$. Their norms in $\Pot$ are bounded by $R+1$ for all
large $n$. The solutions converge in $\Y$, and hence the observation
terms converge, since $12\vfh-14\vfc<0$ by \eqref{43} and the
observation weight is bounded for each fixed $s$. The weighted
derivatives on the left converge weakly along a subsequence, with
limits identified on compact subsets of $Q_T$ by distributional
convergence. Lower semicontinuity yields \eqref{NewCarl}.
\end{proof}

\subsection{Observability}
Combining Lemma \ref{lem_newcarleman} with the energy estimate \eqref{energy_adjoint}, we obtain the observability inequality.

\begin{theorem}\label{thm_obs}
Let $R>0$. There exists $C_*=C_*(T,\alpha,\beta,\omega(\cdot),R)>0$, nondecreasing with respect to $R$, such that for all $\xi\in\Pot$ with $\|\xi\|_{\Pot}\le R$ and all $v_T\in L^2(D_T)$ the solution $v$ of \eqref{adjoint} satisfies
\begin{equation}\label{obs}
\int_{D_0}|v(x,0)|^2dx\le C_*\int_0^T\|v(t)\|^2_{L^2(\omega(t))}dt .
\end{equation}
\end{theorem}

\begin{proof}
We follow \cite[proof of Theorem 3.8]{capistrano2015internal}. By \eqref{energy_adjoint} with $t_1=0$, $t_2=\tau$, integrated over $\tau\in(T/3,2T/3)$,
\[
\|v(0)\|^2_{L^2(D_0)}\le\frac3T C\int_{T/3}^{2T/3}\|v(\tau)\|^2_{L^2(D_\tau)}d\tau .
\]
Fix $s=s_R$, the same for all $\xi$ in the ball; then all the constants below depend on $\xi$ only through $R$, and the best constant valid on the ball is nondecreasing in $R$. On $[T/3,2T/3]$, $\vfc$ and $\vfh$ are bounded from above and from below by positive constants, so that the right-hand side is bounded by $C\ii(s\vfc)^5|v|^2e^{-2s\vfh}$. By Lemma \ref{lem_newcarleman} and since, by \eqref{43}, $12\vfh-14\vfc<0$, the function $s^7e^{s(12\vfh-14\vfc)}\vfc^{37}$ is bounded on $(0,T)$, and \eqref{obs} follows.
\end{proof}

\subsection{Null controllability of the linearized system}
\begin{theorem}\label{thm_linear}
Let $\xi\in\Pot$ with $\|\xi\|_{\Pot}\le R$. For any $q_0\in L^2(D_0)$ there exists $f\in L^2({\mathcal O_T})$ such that the solution $q\in\Y$ of \eqref{lin_forward} with $F=\chi_{\omega(t)} f$ satisfies $q(\cdot,T)=0$ in $D_T$. Moreover,
\begin{equation}\label{o40}
\|f\|^2_{L^2({\mathcal O_T})}\le C_*\|q_0\|^2_{L^2(D_0)},
\end{equation}
where $C_*$ is the constant in \eqref{obs}.
\end{theorem}

\begin{proof}
For the homogeneous adjoint, define a functional on the subspace of
observation traces $v|_{\mathcal O_T}\in L^2(\mathcal O_T)$ by
\[
v|_{\mathcal O_T}\longmapsto-\int_{D_0}q_0(x)v(x,0)\,dx.
\]
By \eqref{obs} this is well defined and has norm at most
$C_*^{1/2}\|q_0\|_{L^2(D_0)}$. Extend it by continuity to the closure of
that subspace and let $f$ be its Riesz representative, which satisfies
\eqref{o40}. By \eqref{duality} with $g=0$, the final state of the forward
solution with this control has zero pairing with every $v_T\in L^2(D_T)$.
Thus $q(\cdot,T)=0$.
\end{proof}

\section{Proof of Theorem \ref{main}}\label{sec5}

Since the constant $C_*$ of Theorem \ref{thm_obs} is uniform on bounded sets of potentials, we can apply a Kakutani fixed point argument as in \cite[Section 3.2]{capistrano2015internal}, the compactness being obtained in the variables $(y,\sigma)$. (The local inversion approach of \cite{CMZ20,loyola2025} could also be adapted.)

Let $\bar u\in\Y$ be as in Theorem \ref{main}, $u_0\in L^2(D_0)$, and set $q_0:=u_0-\bar u_0$. If $u$ solves \eqref{nonlinear}, then $q:=u-\bar u$ solves
\begin{equation}\label{ncn3}
\begin{cases}
q_t+q_x+\big(\bar uq+\frac{q^2}{2}\big)_x+q_{xxx}=\chi_{\omega(t)} f, & (x,t)\in Q_T,\\
q(\alpha(t),t)=q(\beta(t),t)=q_x(\beta(t),t)=0, & t\in(0,T),\\
q(x,0)=q_0(x), & x\in D_0,
\end{cases}
\end{equation}
and we look for $f$ such that $q(\cdot,T)=0$. Note that \eqref{ncn3} is \eqref{lin_forward} with $\xi=\bar u+\frac q2$.

Let $\mathcal X:=L^2(Q_T)$ (a locally convex space) and
\[
\mathbf B:=\Big\{z:\ \|z\sh\|_{L^\infty(0,T';L^2(0,1))}+\|z\sh\|_{L^2(0,T';H^1(0,1))}+\|z\sh\|_{H^1(0,T';H^{-2}(0,1))}\le1\Big\}.
\]
The definition of $\mathbf B$ uses only weakly or weak-$*$ lower semicontinuous norms, so $\mathbf B$ is closed in $\mathcal X$. The solutions subsequently selected from this set have the time continuity given by Proposition \ref{prop_wp}. Since $\Phi$ is a diffeomorphism with bounded Jacobian, $z\mapsto z\sh$ is an isomorphism from $L^2(Q_T)$ onto $L^2(Q')$, and by the Aubin--Lions lemma \cite{simon1986compact}, $\mathbf B$ is a nonempty, convex and compact subset of $\mathcal X$. For $z\in\mathbf B$, the potential $\xi=\bar u+z/2$ belongs to $\Pot$ and satisfies $\|\xi\|_{\Pot}\le\|\bar u\|_{\Y}+1/2$. We set
\[
\bar C:=C_*\big(T,\alpha,\beta,\omega(\cdot),\|\bar u\|_{\Y}+\tfrac12\big),
\]
where $C_*$ is the constant of Theorem \ref{thm_obs} with $R=\|\bar u\|_{\Y}+\frac12$, and we consider controls satisfying
\begin{equation}\label{bound}
\|f\|^2_{L^2({\mathcal O_T})}\le \bar C\|q_0\|^2_{L^2(D_0)},
\end{equation}
and, for $z\in\mathbf B$, we define
\[
\begin{gathered}
\mathcal P(z):=\Big\{q\in\mathbf B:\ \exists f \text{ satisfying \eqref{bound} such that $q$ solves \eqref{lin_forward}}\\ \text{with }\xi=\bar u+\tfrac z2,\ F=\chi_{\omega(t)} f,\ \text{and } q(\cdot,T)=0\Big\}.
\end{gathered}
\]

\smallskip\noindent\emph{$\mathcal P(z)$ is nonempty for $\|q_0\|_{L^2(D_0)}\le\delta$.} Let $z\in\mathbf B$ and $\xi=\bar u+\frac z2$. By Theorem \ref{thm_linear} there is $f$ satisfying \eqref{bound} such that the solution $q$ of \eqref{lin_forward} satisfies $q(\cdot,T)=0$. By Lemma \ref{lem_energy}(i), $\|q\|_{\Y}\le C_1\|q_0\|_{L^2(D_0)}$. Moreover, \eqref{transf_forward} gives $\tilde q_\sigma\in L^2(0,T';H^{-2}(0,1))$, since $\zeta\tilde q\in L^2(Q')$. Hence $\|q\|_{\E}\le C_2\|q_0\|_{L^2(D_0)}$, where $C_1,C_2$ only depend on $T,\alpha,\beta,\omega(\cdot)$ and $\|\bar u\|_{\Y}$. Thus $q\in\mathbf B$ provided that $\|q_0\|_{L^2(D_0)}\le\delta:=1/C_2$. Note also that the elements of $\mathcal P(z)$, being solutions of \eqref{lin_forward}, belong to $\Y$.

\smallskip
We shall apply the following version of Kakutani's fixed point theorem (see e.g. \cite[Theorem 9.B]{Zeidler}).

\begin{theorem}\label{fixed}
Let $\mathcal X$ be a locally convex space, $\mathbf B\subset \mathcal X$ and $\mathcal P:\mathbf B\to2^{\mathbf B}$. Assume that (1) $\mathbf B$ is nonempty, compact and convex; (2) $\mathcal P(z)$ is nonempty, closed and convex for all $z\in\mathbf B$; (3) $\mathcal P$ is upper semicontinuous, i.e., for every closed subset $A$ of $\mathcal X$, the set
\[
\mathcal P^{-1}(A)=\{z\in\mathbf B:\ \mathcal P(z)\cap A\ne\emptyset\}
\]
is closed. Then $\mathcal P$ has a fixed point.
\end{theorem}

\noindent\emph{Convexity.} $\mathcal P(z)$ is convex since \eqref{lin_forward} is linear and \eqref{bound} defines a convex set.

\smallskip\noindent\emph{$\mathcal P(z)$ is closed and $\mathcal P$ is upper semicontinuous.} Let $z^k\in\mathbf B$, $z^k\to z$ in $\mathcal X$ (the case $z^k=z$ gives the closedness), and $q^k\in\mathcal P(z^k)$, with controls $f^k$ satisfying \eqref{bound}, $q^k\to q$ in $\mathcal X$. Extracting subsequences, $f^k\rightharpoonup f$ weakly in $L^2(\mathcal O_T)$ (so $f$ satisfies \eqref{bound}), $(q^k)\sh\rightharpoonup q\sh$ weakly in $L^2(0,T';H^1(0,1))\cap H^1(0,T';H^{-2}(0,1))$ and weakly-$*$ in $L^\infty(0,T';L^2(0,1))$, so that $q\in\mathbf B$. The uniform $H^1(0,T';H^{-2})$ and $L^\infty(0,T';L^2)$ bounds give equicontinuity in $H^{-1}$ by interpolation, while $L^2\hookrightarrow H^{-1}$ is compact. Hence a subsequence converges in $C([0,T'];H^{-1}(0,1))$, which preserves the initial and final values. Since the limit below is an energy solution, these equalities also hold in $L^2$.

{Let $\xi:=\bar u+\frac z2$ and let $w^k$ (resp. $w$) be the solution of \eqref{lin_forward} with potential $\xi$, datum $q_0$ and $F=\chi_{\omega(t)}f^k$ (resp. $\chi_{\omega(t)}f$). By \eqref{lip}, the map $f\mapsto w$ is affine and continuous from $L^2(\mathcal O_T)$ into $L^2(Q_T)$, so $w^k\rightharpoonup w$. Moreover $d^k:=q^k-w^k$ solves \eqref{lin_forward} with potential $\xi$, zero datum and source $-\frac12((z^k-z)q^k)_x$, whose transform has $X_{1/4}$-norm bounded by $C\|(z^k-z)q^k\|_{L^2(Q_T)}$, and by the one-dimensional Gagliardo--Nirenberg inequality and Cauchy--Schwarz in time,
\[
\|(z^k-z)q^k\|^2_{L^2(Q_T)}\le C\|q^k\|^2_{L^\infty(0,T;L^2(D_t))}\|z^k-z\|_{L^2(Q_T)}\|z^k-z\|_{L^2(0,T;H^1(D_t))}\to0 .
\]
By \eqref{lip} (and Remark \ref{rem_potential}), $d^k\to0$ in $L^2(Q_T)$. Hence $q=w$, i.e. $q\in\mathcal P(z)$.} If moreover $q^k\in A$ with $A$ closed, then $q\in\mathcal P(z)\cap A$, which proves the upper semicontinuity.

\smallskip
By Theorem \ref{fixed} there is $q\in\mathbf B$ with $q\in\mathcal P(q)$, i.e., there is a control $f\in L^2({\mathcal O_T})$ satisfying \eqref{bound} such that the solution of \eqref{ncn3} satisfies $q(\cdot,T)=0$. Then $u:=\bar u+q\in\Y$ solves \eqref{nonlinear} and $u(\cdot,T)=\bar u(\cdot,T)$. This completes the proof of Theorem \ref{main}.\qed

{
\subsection*{Proof of Corollary \ref{cor_meet}}
The set $I:=\{t\in(0,T):\ \max(l_1(t),\alpha(t))<\min(l_2(t),\beta(t))\}$ is open and contains $t^*$; pick $[t_0,t_1]\subset I$ and $\eta>0$ with $\min(l_2,\beta)-\max(l_1,\alpha)\ge\eta$ on $[t_0,t_1]$. Then $m_1:=\max(l_1,\alpha)+\frac{\eta}{3}$ and $m_2:=\min(l_2,\beta)-\frac{\eta}{3}$ satisfy (H2) on $[t_0,t_1]$, with $(m_1(t),m_2(t))\subset\omega(t)\cap D_t$, and Theorem \ref{main} applies on $[t_0,t_1]$: there is $\delta_1>0$ such that any $w_0\in L^2(D_{t_0})$ with $\|w_0-\bar u(t_0)\|_{L^2(D_{t_0})}\le\delta_1$ is steered to $\bar u(t_1)$ at time $t_1$ by a control $f_1$ supported in $\{x\in(m_1(t),m_2(t))\}$, with $\|f_1\|\le C\|w_0-\bar u(t_0)\|$.

Let $\|u_0-\bar u_0\|_{L^2(D_0)}\le\delta\le1$ and let $u^{(0)}$ be the solution of \eqref{nonlinear} with $f=0$ (Proposition \ref{prop_nonlinear_wp}). Then $q:=u^{(0)}-\bar u$ solves \eqref{lin_forward} with $\xi=\frac12(u^{(0)}+\bar u)$, $F=0$, $q_0=u_0-\bar u_0$, and by Lemma \ref{lem_energy}(i) and \eqref{apriori2} (which bounds $\|\xi\|_{L^2(0,T;H^1(D_t))}$ in terms of $\|\bar u_0\|_{L^2(D_0)}+1$),
\[
\|u^{(0)}(t_0)-\bar u(t_0)\|_{L^2(D_{t_0})}\le C_0\|u_0-\bar u_0\|_{L^2(D_0)},\qquad C_0=C_0(T,\alpha,\beta,\|\bar u_0\|_{L^2(D_0)}).
\]
Take $\delta:=\min(1,\delta_1/C_0)$, $f:=f_1$ on $(t_0,t_1)$ and $f:=0$ elsewhere. The corresponding solution coincides with $u^{(0)}$ on $[0,t_0]$, reaches $\bar u(t_1)$ at $t_1$, and coincides with $\bar u$ on $[t_1,T]$ by uniqueness (the pieces glue into a solution in $\Y$, since the solutions of Proposition \ref{prop_wp} are defined through an integral equation which is invariant under concatenation in time).\qed
}

\section{Further comments}\label{sec6}

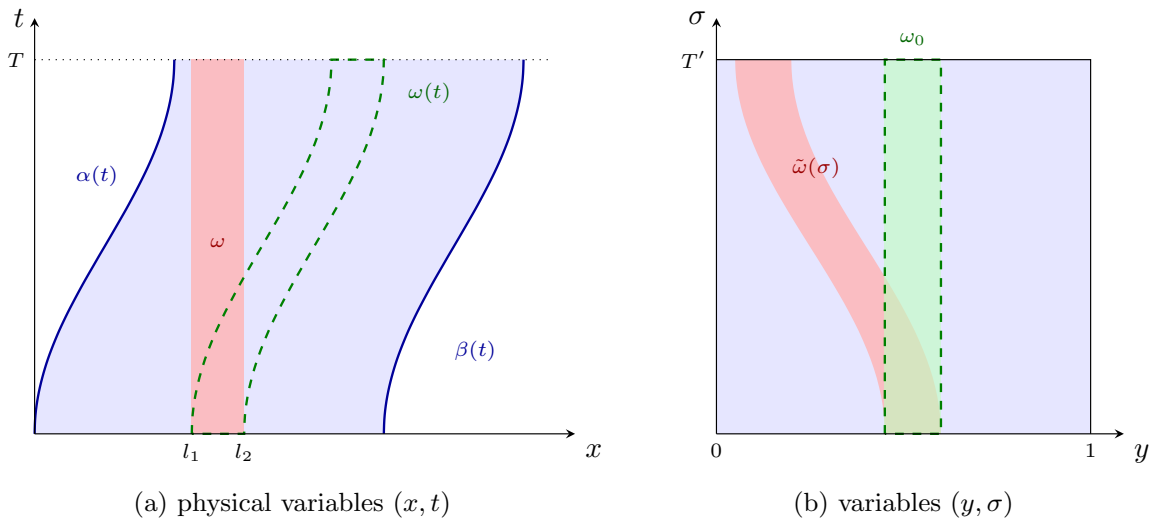
\begin{figure}[ht]
\centering
\scalebox{0.55}{%
\begin{tikzpicture}[>=stealth]
\begin{scope}
\fill[blue!10] plot coordinates {(0.000,0.000) (0.003,0.113) (0.010,0.225) (0.023,0.338) (0.041,0.450) (0.064,0.562) (0.092,0.675) (0.124,0.788) (0.160,0.900) (0.201,1.012) (0.246,1.125) (0.294,1.238) (0.346,1.350) (0.401,1.463) (0.459,1.575) (0.519,1.688) (0.580,1.800) (0.644,1.913) (0.709,2.025) (0.774,2.138) (0.840,2.250) (0.906,2.363) (0.971,2.475) (1.036,2.588) (1.100,2.700) (1.161,2.812) (1.221,2.925) (1.279,3.038) (1.334,3.150) (1.386,3.263) (1.434,3.375) (1.479,3.488) (1.520,3.600) (1.556,3.713) (1.588,3.825) (1.616,3.938) (1.639,4.050) (1.657,4.163) (1.670,4.275) (1.677,4.388) (1.680,4.500) (5.880,4.500) (5.877,4.388) (5.870,4.275) (5.857,4.163) (5.839,4.050) (5.816,3.938) (5.788,3.825) (5.756,3.713) (5.720,3.600) (5.679,3.488) (5.634,3.375) (5.586,3.263) (5.534,3.150) (5.479,3.038) (5.421,2.925) (5.361,2.812) (5.300,2.700) (5.236,2.588) (5.171,2.475) (5.106,2.363) (5.040,2.250) (4.974,2.138) (4.909,2.025) (4.844,1.913) (4.780,1.800) (4.719,1.688) (4.659,1.575) (4.601,1.463) (4.546,1.350) (4.494,1.238) (4.446,1.125) (4.401,1.012) (4.360,0.900) (4.324,0.788) (4.292,0.675) (4.264,0.562) (4.241,0.450) (4.223,0.338) (4.210,0.225) (4.203,0.113) (4.200,0.000)} -- cycle;
\draw[blue!60!black,thick] plot[smooth] coordinates {(0.000,0.000) (0.003,0.113) (0.010,0.225) (0.023,0.338) (0.041,0.450) (0.064,0.562) (0.092,0.675) (0.124,0.788) (0.160,0.900) (0.201,1.012) (0.246,1.125) (0.294,1.238) (0.346,1.350) (0.401,1.463) (0.459,1.575) (0.519,1.688) (0.580,1.800) (0.644,1.913) (0.709,2.025) (0.774,2.138) (0.840,2.250) (0.906,2.363) (0.971,2.475) (1.036,2.588) (1.100,2.700) (1.161,2.812) (1.221,2.925) (1.279,3.038) (1.334,3.150) (1.386,3.263) (1.434,3.375) (1.479,3.488) (1.520,3.600) (1.556,3.713) (1.588,3.825) (1.616,3.938) (1.639,4.050) (1.657,4.163) (1.670,4.275) (1.677,4.388) (1.680,4.500)};
\draw[blue!60!black,thick] plot[smooth] coordinates {(4.200,0.000) (4.203,0.113) (4.210,0.225) (4.223,0.338) (4.241,0.450) (4.264,0.562) (4.292,0.675) (4.324,0.788) (4.360,0.900) (4.401,1.012) (4.446,1.125) (4.494,1.238) (4.546,1.350) (4.601,1.463) (4.659,1.575) (4.719,1.688) (4.780,1.800) (4.844,1.913) (4.909,2.025) (4.974,2.138) (5.040,2.250) (5.106,2.363) (5.171,2.475) (5.236,2.588) (5.300,2.700) (5.361,2.812) (5.421,2.925) (5.479,3.038) (5.534,3.150) (5.586,3.263) (5.634,3.375) (5.679,3.488) (5.720,3.600) (5.756,3.713) (5.788,3.825) (5.816,3.938) (5.839,4.050) (5.857,4.163) (5.870,4.275) (5.877,4.388) (5.880,4.500)};
\fill[red!30,opacity=0.8] (1.890,0) rectangle (2.520,4.5);
\draw[green!50!black,thick,dashed] plot coordinates {(1.890,0.000) (1.893,0.113) (1.900,0.225) (1.913,0.338) (1.931,0.450) (1.954,0.562) (1.982,0.675) (2.014,0.788) (2.050,0.900) (2.091,1.012) (2.136,1.125) (2.184,1.238) (2.236,1.350) (2.291,1.463) (2.349,1.575) (2.409,1.688) (2.470,1.800) (2.534,1.913) (2.599,2.025) (2.664,2.138) (2.730,2.250) (2.796,2.363) (2.861,2.475) (2.926,2.588) (2.990,2.700) (3.051,2.812) (3.111,2.925) (3.169,3.038) (3.224,3.150) (3.276,3.263) (3.324,3.375) (3.369,3.488) (3.410,3.600) (3.446,3.713) (3.478,3.825) (3.506,3.938) (3.529,4.050) (3.547,4.163) (3.560,4.275) (3.567,4.388) (3.570,4.500) (4.200,4.500) (4.197,4.388) (4.190,4.275) (4.177,4.163) (4.159,4.050) (4.136,3.938) (4.108,3.825) (4.076,3.713) (4.040,3.600) (3.999,3.488) (3.954,3.375) (3.906,3.263) (3.854,3.150) (3.799,3.038) (3.741,2.925) (3.681,2.812) (3.620,2.700) (3.556,2.588) (3.491,2.475) (3.426,2.363) (3.360,2.250) (3.294,2.138) (3.229,2.025) (3.164,1.913) (3.100,1.800) (3.039,1.688) (2.979,1.575) (2.921,1.463) (2.866,1.350) (2.814,1.238) (2.766,1.125) (2.721,1.012) (2.680,0.900) (2.644,0.788) (2.612,0.675) (2.584,0.562) (2.561,0.450) (2.543,0.338) (2.530,0.225) (2.523,0.113) (2.520,0.000)} -- cycle;
\draw[->] (0,0) -- (6.5,0) node[below right]{$x$};
\draw[->] (0,0) -- (0,5.0) node[left]{$t$};
\draw[dotted] (0,4.5) -- (6.2,4.5);
\node[left] at (0,4.5) {\scriptsize $T$};
\node[below] at (1.890,0) {\scriptsize $l_1$};
\node[below] at (2.520,0) {\scriptsize $l_2$};
\node[blue!60!black] at (0.75,3.1) {\scriptsize $\alpha(t)$};
\node[blue!60!black] at (5.3,1.0) {\scriptsize $\beta(t)$};
\node[red!60!black] at (2.205,2.3) {\scriptsize $\omega$};
\node[green!40!black] at (4.75,4.1) {\scriptsize $\omega(t)$};
\node at (3.1,-0.85) {\small (a) physical variables $(x,t)$};
\end{scope}
\begin{scope}[xshift=8.2cm]
\fill[blue!10] (0,0) rectangle (4.5,4.5);
\fill[red!30,opacity=0.8] plot coordinates {(2.025,0.000) (2.022,0.113) (2.014,0.225) (2.000,0.338) (1.981,0.450) (1.956,0.562) (1.927,0.675) (1.892,0.788) (1.853,0.900) (1.809,1.012) (1.761,1.125) (1.710,1.238) (1.654,1.350) (1.595,1.463) (1.534,1.575) (1.469,1.688) (1.403,1.800) (1.335,1.913) (1.266,2.025) (1.196,2.138) (1.125,2.250) (1.054,2.363) (0.984,2.475) (0.915,2.588) (0.847,2.700) (0.781,2.812) (0.716,2.925) (0.655,3.038) (0.596,3.150) (0.540,3.263) (0.489,3.375) (0.441,3.488) (0.397,3.600) (0.358,3.713) (0.323,3.825) (0.294,3.938) (0.269,4.050) (0.250,4.163) (0.236,4.275) (0.228,4.388) (0.225,4.500) (0.900,4.500) (0.903,4.388) (0.911,4.275) (0.925,4.163) (0.944,4.050) (0.969,3.938) (0.998,3.825) (1.033,3.713) (1.072,3.600) (1.116,3.488) (1.164,3.375) (1.215,3.263) (1.271,3.150) (1.330,3.038) (1.391,2.925) (1.456,2.812) (1.522,2.700) (1.590,2.588) (1.659,2.475) (1.729,2.363) (1.800,2.250) (1.871,2.138) (1.941,2.025) (2.010,1.913) (2.078,1.800) (2.144,1.688) (2.209,1.575) (2.270,1.463) (2.329,1.350) (2.385,1.238) (2.436,1.125) (2.484,1.012) (2.528,0.900) (2.567,0.788) (2.602,0.675) (2.631,0.562) (2.656,0.450) (2.675,0.338) (2.689,0.225) (2.697,0.113) (2.700,0.000)} -- cycle;
\fill[green!25,opacity=0.6] (2.025,0) rectangle (2.700,4.5);
\draw[green!50!black,thick,dashed] (2.025,0) rectangle (2.700,4.5);
\draw[->] (0,0) -- (4.9,0) node[below right]{$y$};
\draw[->] (0,0) -- (0,5.0) node[left]{$\sigma$};
\draw (4.5,0) -- (4.5,4.5) -- (0,4.5);
\node[left] at (0,4.5) {\scriptsize $T'$};
\node[below] at (0,0) {\scriptsize $0$};
\node[below] at (4.5,0) {\scriptsize $1$};
\node[red!60!black] at (1.2,3.2) {\scriptsize $\tilde\omega(\sigma)$};
\node[green!40!black] at (2.363,4.75) {\scriptsize $\omega_0$};
\node at (2.25,-0.85) {\small (b) variables $(y,\sigma)$};
\end{scope}
\end{tikzpicture}%
}
\caption{{\footnotesize Remark \ref{rem_reduction} with $\ell$ constant and $\alpha(T)-\alpha(0)>|\omega|$. (a) A fixed region $\omega$ (red) and a region $\omega(t)$ attached to the moving domain (green). (b) In the variables $(y,\sigma)$ the attached region is a fixed strip; the fixed one becomes a moving region $\tilde\omega(\sigma)$ with empty intersection, which contains a fixed strip only on short time windows. Theorem \ref{thm_carleman} covers it on the whole interval.}}
\label{fig:remark}
\end{figure}

\begin{remark}[Theorem \ref{main} and the cylindrical theory]\label{rem_reduction}
In the variables of Lemma \ref{lem_transf}, the control region becomes $\tilde\omega(\sigma):=\{(x-\alpha(t))/\ell(t):\ x\in\omega(t)\}$, $\sigma=\sigma(t)$. If $\omega(t)=\{\alpha(t)+\ell(t)y:\ y\in\omega_0\}$ is attached to the moving domain, then $\tilde\omega\equiv\omega_0$, the linearized system and its adjoint are exactly \cite[(3.1)--(3.2)]{capistrano2015internal} with the control region $\omega_0$ and a potential in $Y_{1/4}$, the nonlinear term becomes $\ell\,\tilde u\tilde u_y$, and the proof of \cite[Theorem 1.1]{capistrano2015internal} applies, with the compactness argument of Section \ref{sec5}. In general $\bigcap_\sigma\tilde\omega(\sigma)$ may be empty (for instance if $\ell$ is constant, $\omega$ is fixed and $\alpha(T)-\alpha(0)>|\omega|$; see Figure \ref{fig:remark}). However, by (H2) and the continuity of $\alpha,\beta,l_1,l_2$, there are a time window $[t_0,t_1]$ and an interval $\omega_0\Subset(0,1)$ with $\omega_0\subset\tilde\omega(\sigma)$ for $\sigma\in[\sigma(t_0),\sigma(t_1)]$. On this window \cite[Theorem 3.8]{capistrano2015internal} applies to the transformed adjoint system, and the argument of Section \ref{sec5}, combined with the localization in time used in the proof of Corollary \ref{cor_meet}, also yields Theorem \ref{main} without Theorem \ref{thm_carleman} (the explicit dependence of the constants stated in Theorem \ref{main} then requires to track those of \cite{capistrano2015internal} with respect to $\omega_0$ and to the window).

Theorem \ref{thm_carleman} gives more: an estimate on the whole interval $(0,T)$, in the physical variables, with an observation on $\omega(t)$ for every $t$, the traces of $q_x,q_{xx}$ on $\Sigma_\alpha$ and an explicit threshold $s\ge C(T,\psi)(1+\|\alpha'\|_\infty)^{1/2}$. The identity and the boundary traces can be used in formulating inverse problems and in studying the dependence of control costs on domain motion. Boundary observation on $\Sigma_\alpha$ would require an estimate with boundary data on the observation side. That estimate, along with quantitative control costs, is left for future work.
\end{remark}

{
\subsection{Explicit trajectories in a translating domain}
Let $\alpha(t)=a+ct$, $\beta(t)=a+\ell+ct$. Then $\bar u(x,t)=U(x-ct)$ solves \eqref{nonlinear} with $f=0$ if and only if $U''+(1-c)U+\frac12U^2=A$ for some constant $A$, with $U(a)=U(a+\ell)=U'(a+\ell)=0$; the first integral $\frac12U'^2+\frac{1-c}2U^2+\frac16U^3-AU=0$ then gives $U'(a)=0$. For $U_1<0<U_3$, let
\[
c=1+\frac{U_1+U_3}{3},\quad A=-\frac{U_1U_3}{6},\quad \mu=\sqrt{\frac{U_3-U_1}{12}},\quad k^2=\frac{U_3}{U_3-U_1},\]
\[
U(\xi)=U_3\,\mathrm{cn}^2\big(\mu(\xi-a)-K(k),k\big),
\]
where $K(k)$ is the complete elliptic integral of the first kind. This gives a trajectory whenever $\ell=2nK(k)/\mu$ for some positive
integer $n$. Its speed is
\[
c=1+\frac{16n^2(2k^2-1)K(k)^2}{\ell^2}.
\]
For $0<k<1/\sqrt 2$, the bound
$K(k)\le\pi/(2\sqrt{1-k^2})$ implies
$16(1-2k^2)K(k)^2<4\pi^2$. This expression tends to $4\pi^2$ as
$k\to0$ and tends to $0$ as $k\to1/\sqrt2$. Thus a profile with
$n$ periods can have $c<0$ precisely when $\ell<2n\pi$, and standing
profiles with $c=0$ exist throughout that same range. The elliptic-function construction is related to that of
\cite[Section 2]{Crepeau01} for standing profiles at critical lengths. For a fixed region $\omega=(l_1,l_2)\subset D_0$, (H2) holds for $T<(l_1-a)/c$ if $c>0$ and for $T<(a+\ell-l_2)/|c|$ if $c<0$, and Corollary \ref{cor_meet} applies for every $T$.
}

\subsection{Lower-order terms and other weights}
{Lower order terms $b(x,t)u_x+d(x,t)u$, $b,d\in L^\infty(Q_T)$, can be added in Theorem \ref{thm_carleman}, as in \cite{loyola2025}; we also expect the two-parameter weights of \cite{FI96,loyola2025} to work in $Q_T$.}


\begin{thebibliography}{99}

\bibitem{audiard2019} C. Audiard, \emph{Global Strichartz estimates for the Schr\"odinger equation with non zero boundary conditions and applications}, Ann. Inst. Fourier (Grenoble) \textbf{69} (2019), 31--80.

\bibitem{BC81} {C. Bardos and G. Chen, \emph{Control and stabilization for the wave equation. III. Domain with moving boundary}, SIAM J. Control Optim. \textbf{19} (1981), 123--138.}

\bibitem{BCCM14} L. Baudouin, E. Cerpa, E. Crépeau and A. Mercado, \emph{On the determination of the principal coefficient from boundary measurements in a KdV equation}, J. Inverse Ill-Posed Probl. \textbf{22} (2014), 819--845.

\bibitem{benia2020existence} Y. Benia and A. Scapellato, \emph{Existence of solution to Korteweg--de Vries equation in a non-parabolic domain}, Nonlinear Anal. \textbf{195} (2020), 111758.

\bibitem{BBSV08} {E. Bisognin, V. Bisognin, M. Sep\'ulveda and O. Vera Villagr\'an, \emph{Coupled system of Korteweg--de Vries equations type in domains with moving boundaries}, J. Comput. Appl. Math. \textbf{220} (2008), 290--321.}

\bibitem{BSZ} J. L. Bona, S. M. Sun and B.-Y. Zhang, \emph{A nonhomogeneous boundary-value problem for the Korteweg--de Vries equation posed on a finite domain}, Comm. Partial Differential Equations \textbf{28} (2003), 1391--1436.

\bibitem{boussinesq} J. Boussinesq, \emph{Essai sur la théorie des eaux courantes}, Mémoires présentés par divers savants à l'Acad. Sci. Inst. Nat. France \textbf{23} (1877), 1--680.

\bibitem{capistrano2015internal} R. A. Capistrano-Filho, A. F. Pazoto and L. Rosier, \emph{Internal controllability of the Korteweg--de Vries equation on a bounded domain}, ESAIM Control Optim. Calc. Var. \textbf{21} (2015), 1076--1107.

\bibitem{Cerpa07} E. Cerpa, \emph{Exact controllability of a nonlinear Korteweg--de Vries equation on a critical spatial domain}, SIAM J. Control Optim. \textbf{46} (2007), 877--899.

\bibitem{Cerpa14} E. Cerpa, \emph{Control of a Korteweg--de Vries equation: a tutorial}, Math. Control Relat. Fields \textbf{4} (2014), 45--99.

\bibitem{CMZ20} E. Cerpa, C. Montoya and B.-Y. Zhang, \emph{Local exact controllability to the trajectories of the Korteweg--de Vries--Burgers equation on a bounded domain with mixed boundary conditions}, J. Differential Equations \textbf{268} (2020), 4945--4972.

\bibitem{CC04} J.-M. Coron and E. Crépeau, \emph{Exact boundary controllability of a nonlinear KdV equation with critical lengths}, J. Eur. Math. Soc. \textbf{6} (2004), 367--398.

\bibitem{CSRZ14} F. W. Chaves-Silva, L. Rosier and E. Zuazua, \emph{Null controllability of a system of viscoelasticity with a moving control}, J. Math. Pures Appl. \textbf{101} (2014), 198--222.
\bibitem{Crepeau01} {E. Crépeau, \emph{Exact boundary controllability of the Korteweg--de Vries equation around a non-trivial stationary solution}, Internat. J. Control \textbf{74} (2001), 1096--1106.}

\bibitem{Crepeau16} E. Crépeau, \emph{Exact boundary controllability of the Korteweg--de Vries equation with a piecewise constant main coefficient}, Systems Control Lett. \textbf{97} (2016), 157--162.

\bibitem{CLG13} {L. Cui, X. Liu and H. Gao, \emph{Exact controllability for a one-dimensional wave equation in non-cylindrical domains}, J. Math. Anal. Appl. \textbf{402} (2013), 612--625.}

\bibitem{doronin2007kdv} G. G. Doronin and N. A. Larkin, \emph{KdV equation in domains with moving boundaries}, J. Math. Anal. Appl. \textbf{328} (2007), {503--517}.

\bibitem{FLM16} {E. Fern\'andez-Cara, J. L\'imaco and S. B. de Menezes, \emph{On the controllability of a free-boundary problem for the 1D heat equation}, Systems Control Lett. \textbf{87} (2016), 29--35.}

\bibitem{FI96} A. V. Fursikov and O. Yu. Imanuvilov, \emph{Controllability of Evolution Equations}, Lecture Notes Series 34, Seoul National University, Seoul, 1996.

\bibitem{GG} O. Glass and S. Guerrero, \emph{Some exact controllability results for the linear KdV equation and uniform controllability in the zero-dispersion limit}, Asymptot. Anal. \textbf{60} (2008), 61--100.

\bibitem{kdv1895} D. J. Korteweg and G. de Vries, \emph{On the change of form of long waves advancing in a rectangular canal, and on a new type of long stationary waves}, Philos. Mag. \textbf{39} (1895), 422--443.

\bibitem{KK14} {E. Knobloch and R. Krechetnikov, \emph{Problems on time-varying domains: formulation, dynamics, and challenges}, Acta Appl. Math. \textbf{137} (2015), 123--157.}

\bibitem{LMZ02} J. Límaco, L. A. Medeiros and E. Zuazua, \emph{Existence, uniqueness and controllability for parabolic equations in non-cylindrical domains}, Mat. Contemp. \textbf{23} (2002), 49--70.

\bibitem{LLTT17} J. Le Rousseau, G. Lebeau, P. Terpolilli and E. Trélat, \emph{Geometric control condition for the wave equation with a time-dependent observation domain}, Anal. PDE \textbf{10} (2017), 983--1015.
\bibitem{loyola2025} C. Loyola, \emph{Carleman estimates for the Korteweg--de Vries equation with piecewise constant main coefficient}, Appl. Math. Optim. \textbf{94} (2026), Paper No. 15.

\bibitem{MRR13} P. Martin, L. Rosier and P. Rouchon, \emph{Null controllability of the structurally damped wave equation with moving control}, SIAM J. Control Optim. \textbf{51} (2013), 660--684.
\bibitem{MM94} {M. M. Miranda and L. A. Medeiros, \emph{Contr\^olabilit\'e exacte de l'\'equation de Schr\"odinger dans des domaines non cylindriques}, C. R. Acad. Sci. Paris S\'er. I Math. \textbf{319} (1994), 685--689.}

\bibitem{pazy} A. Pazy, \emph{Semigroups of Linear Operators and Applications to Partial Differential Equations}, Applied Mathematical Sciences 44, Springer-Verlag, New York, 1983.

\bibitem{Rogers23} {C. Rogers, \emph{On mKdV and associated classes of moving boundary problems: reciprocal connections}, Meccanica \textbf{58} (2023), 1633--1640.}

\bibitem{Rosier} L. Rosier, \emph{Exact boundary controllability for the Korteweg--de Vries equation on a bounded domain}, ESAIM Control Optim. Calc. Var. \textbf{2} (1997), 33--55.

\bibitem{Rosier04} L. Rosier, \emph{Control of the surface of a fluid by a wavemaker}, ESAIM Control Optim. Calc. Var. \textbf{10} (2004), 346--380.

\bibitem{RZ96} D. L. Russell and B.-Y. Zhang, \emph{Exact controllability and stabilizability of the Korteweg--de Vries equation}, Trans. Amer. Math. Soc. \textbf{348} (1996), 3643--3672.

\bibitem{Sengouga18} {A. Sengouga, \emph{Observability and controllability of the 1-D wave equation in domains with moving boundary}, Acta Appl. Math. \textbf{157} (2018), 117--128.}

\bibitem{simon1986compact} J. Simon, \emph{Compact sets in the space $L^p(0,T;B)$}, Ann. Mat. Pura Appl. (4) \textbf{146} (1987), 65--96.

\bibitem{Zeidler} E. Zeidler, \emph{Nonlinear Functional Analysis and its Applications I: Fixed-Point Theorems}, Springer-Verlag, New York, 1986.

\end{thebibliography}
\end{document}